\documentclass[11pt,reqno]{amsart}
\usepackage[T1]{fontenc}
\usepackage{amsmath,amssymb}
\usepackage{newtxtext,newtxmath}

\usepackage[letterpaper,textwidth=5.95in,textheight=8.65in,centering,headheight=14pt,headsep=17pt]{geometry}
\usepackage{graphicx,booktabs,array,enumitem,microtype,xcolor}
\makeatletter
\newcommand{\wolframfigure}[1]{%
  \begingroup
  \@ifundefined{Gread@transgroupfalse}{}{\let\Gread@transgrouptrue\Gread@transgroupfalse}%
  \includegraphics[width=.99\linewidth]{#1}%
  \endgroup}
\makeatother
\definecolor{deepblue}{HTML}{164E68}
\usepackage[unicode,colorlinks=true,allcolors=deepblue,bookmarksnumbered=true,
pdfauthor={Vignon Oussa},pdftitle={What Time Reveals \textemdash\ Open Problems in Dynamical Sampling Posed by Akram Aldroubi}]{hyperref}
\newtheorem{thm}{Theorem}[section]
\newtheorem{prop}[thm]{Proposition}
\newtheorem{cor}[thm]{Corollary}
\newtheorem{lem}[thm]{Lemma}
\theoremstyle{definition}
\newtheorem{ex}[thm]{Example}
\newtheorem*{problem}{Question}
\newtheorem{rem}[thm]{Remark}
\newcommand{\R}{\mathbb R}\newcommand{\C}{\mathbb C}
\newcommand{\Z}{\mathbb Z}\newcommand{\N}{\mathbb N}
\newcommand{\norm}[1]{\lVert#1\rVert}\newcommand{\abs}[1]{\lvert#1\rvert}
\newcommand{\spn}{\operatorname{span}}\newcommand{\ran}{\operatorname{ran}}
\newcommand{\dist}{\operatorname{dist}}
\newcommand{\eps}{\varepsilon}\newcommand{\dd}{\,\mathrm{d}}
\newcommand{\code}[1]{\texttt{\detokenize{#1}}}
\newcommand{\arx}[1]{\href{https://arxiv.org/abs/#1}{arXiv:#1}}
\newcommand{\refpage}[1]{\S\ref{#1}}
\newcommand{\sub}[1]{\subsection{#1}}
\setlist[enumerate]{leftmargin=2em,itemsep=3pt,topsep=4pt}
\setlist[itemize]{label={$\bullet$},leftmargin=1.5em,itemsep=2pt,topsep=3pt}
\allowdisplaybreaks[1]
\title[On Akram Aldroubi's open problems in dynamical sampling]{{\large What Time Reveals}\\[5pt]
{\small Open Problems in Dynamical Sampling\\
Posed by Akram Aldroubi}}
\author{Vignon Oussa}
\address{Department of Mathematics, Bridgewater State University, Bridgewater, Massachusetts, USA}
\email{voussa@bridgew.edu}
\date{IWOTA 2026, Qu\'ebec City \enspace$\cdot$\enspace Preprint, 25 December 2026}
\begin{document}
\begin{abstract}
We consider a collection of open problems posed by Akram Aldroubi
in the course of his work on dynamical sampling. Let $A$ be a bounded
normal operator and fix a bounded measurable choice of argument. We prove
that if the continuous powers of $A$ acting on a countable family of
vectors give rise to a frame on one finite interval $[0,T]$, then
they give rise to a frame on $[0,L]$ for every $L>0$. This settles
a conjecture of Aldroubi, Huang and Petrosyan. The proof uses analytic
continuation in a quotient of a space of operators. A translation
group exhibits a positive critical time. We also characterize the
sampling sets of bounded local multiplicity for positive Carleson
spectra, distinguish recovery of a limiting source from recovery of
its transient, and determine which Jordan orders a single probe can
detect. The accompanying Lean~4 archive contains the formal proofs
specified in Appendix~\ref{formal}.
\end{abstract}
\dedicatory{To Akram Aldroubi, who taught us how much one can learn\\ by returning to the same point.}
\maketitle
\section{Introduction}\label{intro}

\subsection{A question of Akram Aldroubi}

Akram Aldroubi was kind enough to share with me a draft of his book
\emph{Sampling Theory: From Classical to Dynamical Sampling}
\cite{Book}. The present paper grew out of the open problems he posed
there. I would like to begin with one of them. Its formulation is so
natural that one is tempted to give an answer almost immediately.
The difficulty becomes apparent as soon as one attempts to justify
the answer.

Let $A$ be a bounded normal operator on a separable Hilbert space
$\mathcal H$, and let $\mathcal G\subset\mathcal H$ be countable.
Suppose that for some $T>0$ there exist constants $0<c_T\le C_T<\infty$
such that
\[
 c_T\norm f^2\le
 \sum_{g\in\mathcal G}\int_0^T\abs{\langle f,A^tg\rangle}^2\,\dd t
 \le C_T\norm f^2,\qquad f\in\mathcal H.
\]
\begin{quote}
\itshape
How much of the interval $[0,T]$ can one remove and still retain
the frame property?
\end{quote}
In the invertible self-adjoint case, Aldroubi, Huang and Petrosyan
\cite{AHP} proved that one may replace $T$ by \emph{any} positive
number. They conjectured that the same conclusion holds for normal
reductive operators. We prove it for bounded normal operators with
a bounded choice of argument.

There is a subtlety here. Analytic continuation readily accounts for
the preservation of completeness. If all the coefficients of a fixed
$f$ vanish on a shorter interval, they vanish on the original interval,
and hence $f=0$. A lower frame bound may, however, be lost along a
sequence of unit vectors, none of which has all its coefficients equal
to zero. It is precisely this possibility that has to be excluded.
In Section~\ref{window} we apply analytic continuation to an
operator-valued function with values in a quotient space. In this way
the estimate survives the passage from one interval to another.

\subsection{What time reveals}

Consider the heat equation $u_t=u_{xx}$ on $[0,\pi]$ with homogeneous
Dirichlet boundary conditions and initial temperature
\[
              u(x,0)=a\sin x+b\sin 3x+c\sin 2x .
\]
A thermometer placed at the midpoint of the rod records
\[
                 u(\pi/2,t)=ae^{-t}-be^{-9t}.
\]
At time zero, $a=b=1$ and $a=b=0$ give exactly the same reading.
An instant later the cancellation has disappeared. In fact, for
$0\le s<t$, the determinant of the two equations in $a,b$ is
\[
          e^{-9s-t}\bigl(1-e^{-8(t-s)}\bigr)>0.
\]
Thus readings at any two distinct times determine $a$ and $b$, although the
reconstruction becomes arbitrarily ill-conditioned as $t$ approaches
$s$. As for $c$, a lifetime of observations at the midpoint would
leave us precisely where we started.

\begin{figure}[htbp]
\centering
\wolframfigure{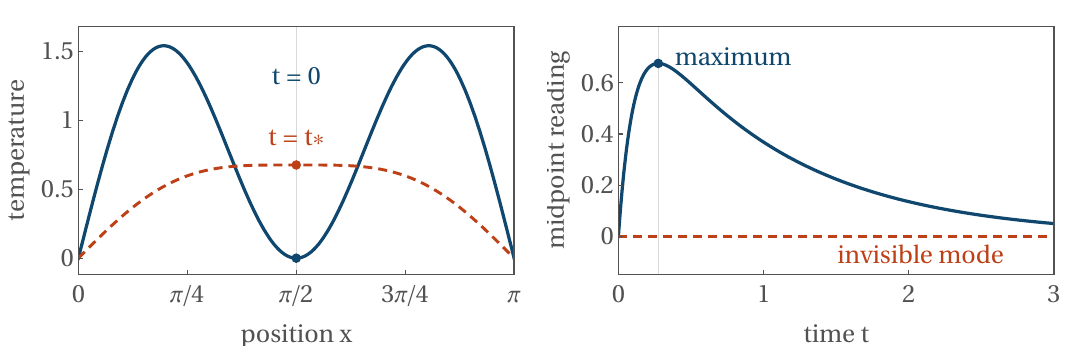}
\caption{At the same point on the rod. On the left are the temperature
profiles for $a=b=1$, $c=0$, at $t=0$ and $t_*= (\log 9)/8$.
On the right the solid curve is the midpoint reading, maximal at
$t_*$. The dashed line is the contribution of $\sin 2x$ at all times.}
\label{fig:rod}
\end{figure}

The example is elementary. It illustrates an idea whose systematic
development owes a great deal to the mathematical leadership of Akram
Aldroubi. To sample the same point a second time is, in general, to
ask a different question of the initial state. Indeed, the identity
\[
           \langle T(t)f,g\rangle=\langle f,T(t)^*g\rangle
\]
places the geometry of an entire family of vectors at the disposal of
a single stationary sensor. In their work on dynamical sampling,
Aldroubi, Cabrelli, Molter and Tang \cite{ACMT} showed how the spectral
structure of the evolution governs the extent to which observations
made at different times can compensate for a paucity of spatial
samples. In infinite dimensions this point of view leads, quite
remarkably, to Carleson's interpolation condition. The passage to
continuous powers in \cite{AHP} leads in turn to the question with
which we began.

There is a further development in this circle of ideas which I find
particularly appealing. In the work of Aldroubi, Huang, Kornelson and
Krishtal \cite{Predict}, one seeks to determine when a source has
acted on the system and what it has contributed. In the work of
Aldroubi and Krishtal \cite{AK}, one seeks spectral information about
the evolution itself. The thermometer has remained in place. The unknown
has changed twice.

For me, one of the pleasures of reading Akram's manuscript was to
encounter, in the midst of a carefully developed theory, a question
as disarmingly simple as the one about the length of an interval.
One can read the frame inequalities above in a few seconds. How long
must one actually observe? It is in the passage from the first
statement to the second question that I recognize so much of Akram's
influence on the subject. I am grateful to him for leaving room in
his book for the reader to become a participant.

\subsection{The problems considered here}

A convenient way of organizing the questions is to write
\[
 y(t)=CT(t)x_0+\int_{(0,t]}CT(t-s)B\,\mathrm dw(s).
\]
Depending on the problem, the unknown is $x_0$, $w$ or $T$.
Even after the unknown has been specified, one has to be rather
careful about what it means to recover it. Two inputs can have
different first values and give rise to identical observations,
although their common limiting profile is stably recoverable.
We give such an example in Section~\ref{transient}.

We have grouped the problems posed in the book under seven headings.
The headings and the precise formulations adopted here are our own.
Some of the questions admit a characterization, others a sufficient
condition or a counterexample. The table indicates the scope of the
answers and refers the reader to the corresponding formal statements
in Appendix~\ref{formal}. For a broader account of dynamical sampling
and its relation to control theory, we refer to \cite{Survey,Control}.

\smallskip
\noindent
{\small\renewcommand{\arraystretch}{1.20}\setlength{\tabcolsep}{3pt}
\begin{tabular}{@{}>{\raggedright\arraybackslash}p{.205\linewidth}>{\raggedright\arraybackslash}p{.276\linewidth}>{\raggedright\arraybackslash}p{.378\linewidth}r@{}}
\toprule
Topic & Question & Result & Lean\\
\midrule
\hyperref[window]{Observation windows} & How short can the observation interval be? & Frame bounds transfer to every positive length under analyticity. A translation group has a threshold. & \ref{ap:windows}\\
\hyperref[annuli]{Powers and frames} & Which sampling times give a complete family or a frame? & Decay-scale counts characterize one class. Finite Gram tests and block inequalities cover general phases. & \ref{ap:sets}\\
\hyperref[period]{Source recovery} & Can a limiting profile or a whole input be recovered? & A frequency test determines the optimal profile bound. A separate filter test detects lost transients. & \ref{ap:profiles}\\
\hyperref[burst]{Burst detection} & Can jumps be isolated from a changing background? & Error and spacing bounds identify detectable jumps. Two measured moments give a time interval. & \ref{ap:bursts}\\
\hyperref[nonlinear]{Nonlinear and phaseless data} & What survives nonlinear evolution or loss of phase? & An observer recovers profiles under a contraction condition. A real phase test gives a stability constant. & \ref{ap:phase}\\
\hyperref[identify]{System identification} & When do probes determine the whole evolution? & Density and separation conditions decide identification in fixed coordinates. & \ref{ap:generator}\\
\hyperref[jordan]{Visible spectra} & Which spectral information survives a single probe? & Two clocks determine visible Jordan orders from a finite grid under a dimension bound. & \ref{ap:visible}\\
\bottomrule
\end{tabular}}\par
\medskip

We use complex Hilbert spaces unless specified otherwise and take the
inner product linear in the first variable. A lower bound for a linear map
$J$ means $\norm{Jx}\ge c\norm x$ for a constant $c>0$ independent of $x$.
We write $u\asymp v$ for two inequalities with strictly positive uniform
constants. All statements of exact recovery use noiseless data unless a
noise radius is displayed. Appendix~\ref{formal} identifies the statements
checked in Lean and the hypotheses at which each formal proof begins.

\section{The length of an observation window}\label{window}
\begin{problem}[Observation windows]
For continuous powers of a normal operator, does a frame on one finite
interval $[0,T]$ give a frame on $[0,L]$ for every $L>0$? Does the same
conclusion hold for every strongly continuous semigroup?
\end{problem}

Aldroubi, Huang and Petrosyan \cite[Theorem 5.5 and Conjecture 5.6]{AHP}
proved the invertible self-adjoint case and asked for the normal reductive
case. See also \cite[Theorem 2.13 and Conjecture 2]{Survey}. We use a closed subspace of observation operators. This allows
analytic continuation to preserve a \emph{uniform} estimate over all unit
vectors, even though the unit sphere need not be compact.

Let $U(t)$ be a semigroup of bounded operators on a Hilbert space for $t\ge0$, with $U(0)=I$, strongly measurable orbits and real analytic dependence in operator norm for $t>0$. For countable $G$ set
\[
 E_b(x)=\int_0^b\sum_{g\in G}|\langle x,U(t)g\rangle|^2\dd t.
\]

\begin{thm}[Window transfer]\label{th:window}

If $a\norm{x}^2\le E_T(x)\le B\norm{x}^2$ for $0<T<\infty$ and $0<a\le B<\infty$, then for each $L>0$ finite, $E_L$ has positive lower and finite upper frame bounds. They may depend on $L$.
\end{thm}
\begin{proof}
Every interval of length $T$ starting at $s$ contributes $E_T(U(s)^*x)$. A finite cover therefore gives the upper bound for any $L$. The lower bound for $L\ge T$ is immediate. Fix $0<L<T$ and put $b=L/2$.
The map
\[
 Jx=(\langle x,U(t)g\rangle)_{t\in[0,b],g\in G},\qquad
 J:H\longrightarrow Y=L^2([0,b],\ell^2(G))
\]
is bounded by $\sqrt B$. Regard all spaces as real for analyticity. The map $F(s)=J U(s)^*$ is operator-norm analytic for $s>0$, and
\[
 \norm{F(s)x}^2=E_{s+b}(x)-E_s(x).
\]
Write $p(x)=\sqrt{E_L(x)}$. In the space of bounded operators from $H$ to $Y$ consider the linear subspace
\[
 D=\{V:\ \text{some } K\ge0\text{ satisfies }\norm{Vx}\le Kp(x)\text{ for all }x\}.
\]
For $0\le s<b$ we have $F(s)\in D$ with $K=1$. The quotient map by the norm closure $\overline D$ is bounded linear. Its composition with $F$ vanishes on $(0,b)$, so the real analytic identity theorem gives $F(s)\in\overline D$ for every $s>0$. At $s=0$ we already have membership.

Take $m=\lceil T/b\rceil$ and $s_j=jb$, $0\le j<m$. For each unit $x$, one translate satisfies $\norm{F(s_j)x}\ge c=\sqrt{a/m}$ by the cover of $[0,T]$. For each $j$, approximate $F(s_j)$ in operator norm to within $c/2$ by an element of $D$ with constant $K_j$. Hence
\[
 c\le c/2+(1+\textstyle\sum_j K_j)p(x).
\]
This gives a uniform strictly positive lower bound after squaring and using homogeneity. The argument only uses the integrated upper bound. It does not require a pointwise bound on the original sensors.
\end{proof}

For later comparison with the formal statement, let $J_b$ denote analysis
on $[0,b]$ extended by zero in $L^2([0,\infty),\ell^2(G))$. These maps are
bounded by the finite-cover argument above, and satisfy
\begin{equation}\tag{W}\label{eq:join}
 \norm{J_{s+b}x}^2=\norm{J_sx}^2+\norm{J_bU(s)^*x}^2,\qquad s,b\ge0.
\end{equation}
For a countable sensor family, the coordinate functions are measurable.
Tonelli's theorem and the integrated bound imply square summability almost
everywhere for each $x$. Extension by zero therefore defines the indicated
linear map on equivalence classes. Translations of null sets cause no
difficulty in \eqref{eq:join}. In fact, the proof applies to any family
of bounded analysis maps with this identity and an analytic adjoint evolution.

\sub{An argument using only finite sensor sets}\label{finitewindow}
There is a useful way to run the argument without introducing an analysis
operator taking values in a space of functions. Write $W(t)=U(t)^*$.
For any finite subset $F$ of sensors let
\[
 Q_F(b,x)=\sum_{i\in F}\int_0^b\norm{C_i W(t)x}^2\dd t.
\]
Here $C_i$ may be vector valued. Suppose each term is locally integrable.
Use the supremum over $F$ as the total energy. For a countable family
this agrees with the preceding integral by monotone convergence. In
particular no upper bound on the instantaneous sum has been used.

Choose $b=\min(T,L/2)$. Let $\mathcal D$ consist of operators $V$ for
which some $c\ge0$ gives $Q_F(b,Vx)\le cQ_F(L,x)$ for all $F,x$.
This is a real linear subspace by the squared triangle inequality. It
contains $W(s)$ for $0\le s<b$, by translation and positivity. The
quotient argument above shows that its norm closure contains every
$W(s)$ for $s\ge0$. Approximate $W(s)$ to within
$\sqrt{\varepsilon/(2B)}$ by $V\in\mathcal D$. Then
\[
 Q_F(b,W(s)x)\le 2Q_F(b,(W(s)-V)x)+2Q_F(b,Vx)
 \le\varepsilon\norm{x}^2+2cQ_F(L,x).
\]
For $m b\ge T$ sum this bound over $s=0,b,\ldots,(m-1)b$ with
$\varepsilon=a/(2m)$ and take the supremum over $F$. Moving
$a\norm{x}^2/2$ to the left gives a positive lower bound at $L$.
The same proof works if the original lower inequality is witnessed by
one finite set depending on $x$. Such a witness exists after halving
any positive lower bound for the supremum. In the other direction each
finite upper bound passes to the sum. This is the proof used for the
sensor family in the formalization.

\subsection{Normal powers}
\begin{cor}\label{th:normal}
Let $A$ be bounded and normal, and use a fixed bounded Borel argument
on its nonzero spectrum to define the powers. Then the frame property
on $[0,T]$ is independent of $T\in(0,\infty)$.
\end{cor}
\begin{proof}
For a bounded normal $A$ choose a bounded measurable argument $\theta$ on its nonzero spectrum, for example the principal argument. Use
\[
 u_z(\lambda)=\exp(z(\log|\lambda|+i\theta(\lambda))),\qquad
 u_z(0)=0,\qquad \Re z>0.
\]
Here $e^{i\theta(\lambda)}=\lambda/|\lambda|$. Positive real times give a semigroup by the Borel functional calculus. Set $U(0)=I$. For any closed disk in the right half-plane, $|u_z(\lambda)|$ is bounded uniformly over that disk and the spectrum, since
\[
 |u_z(\lambda)|\le \max(1,\norm A^{\Re z}) e^{\norm\theta_\infty |\Im z|}.
\]
Uniform scalar Cauchy estimates on such a disk give a Taylor series converging in the supremum norm on each smaller concentric disk. The bounded functional calculus carries that series to an operator-norm convergent series. Thus $U(t)=u_t(A)$ satisfies the window theorem. If $\ker A\ne0$, that kernel is invisible at almost every time and no lower bound holds on the whole space.
\end{proof}
\sub{Constructing the Borel calculus used in the proof}\label{sec:borel}
Here is how to start from the operator itself. This construction is
useful when the principal argument jumps on the spectrum. Put
$K=\sigma(A)$ and write $\Phi$ for the continuous functional calculus.
For each $x\in H$ the positive functional
$f\mapsto\langle\Phi(f)x,x\rangle$ on real continuous functions
determines a finite regular measure $\mu_x$ with mass $\norm x^2$.
The identity
\[
 \norm{\Phi(u)x}^2=\int_K |u|^2\dd\mu_x \quad (u\in C(K))
\]
extends $u\mapsto\Phi(u)x$ to an isometry $J_x$ on $L^2(\mu_x)$,
with image the cyclic subspace of $x$. For bounded Borel $f$ put
$T_f x=J_x[f]$. Then $\norm{T_f x}\le\norm f_\infty\norm x$.

The measures depend on the vector. To check additivity, approximate
$f$ by one sequence of continuous functions in
$L^2(\mu_x+\mu_y+\mu_{x+y})$. The same sequence converges in all
three component norms, so additivity of each continuous operator
passes to the limit. Using $\mu_x+\mu_{cx}$ gives homogeneity.
For continuous $u$, approximation in $L^2(\mu_x+\mu_{\Phi(u)x})$
gives $T_f\Phi(u)x=T_{fu}x$. Approximate a bounded Borel $g$ by
continuous $u_n$ in $L^2(\mu_x)$ and use
$\norm{f(u_n-g)}_2\le\norm f_\infty\norm{u_n-g}_2$. This proves
$T_fT_g=T_{fg}$. Approximation with $\mu_x+\mu_y$ in the adjoint
identity gives $T_f^*=T_{\overline f}$. The coordinate function
recovers $A$, and the constant function one gives $I$. Thus the
construction handles the zero spectral subspace and provides the
operators used below without choosing global spectral coordinates.

\sub{Truncating the logarithm}\label{trunc}
Here are the precise spectral inputs needed to verify analyticity.
Work on the nonzero spectral part with the Banach algebra of bounded
Borel multipliers in supremum norm. Write $\ell=\log|\lambda|-i\theta$
for the adjoint evolution. Choose $M\ge0$ bounding $\Re\ell$ from above
and $|\Im\ell|$ from above. At level $n$ replace $\ell$ by $-n$ on
$\{\Re\ell<-n\}$, obtaining a bounded multiplier $\ell_n$. For any
$t>0$ and all $\Re z>t/2$, $|\Im z|<1$,
\[
 \norm{\exp(z\ell_n)-\exp(z\ell)}_\infty
       \le 2\exp(M-nt/2).
\]
Indeed on the changed set each exponential obeys half this bound and
elsewhere the difference is zero. The entire multiplier curves converge
uniformly on this neighborhood, hence the limit is holomorphic there.
One may use any Banach algebra whose continuous evaluation characters
determine its norm and supply these multipliers. The bounded calculus
maps the nonzero part into operators, extended by zero on the kernel at
positive times. The bound $\norm{\exp(t\ell)}_\infty\le e^{bM}$ for
$0<t\le b$ gives integrability even if the value at zero is $I$.
This argument avoids a positive lower bound on $|\lambda|$.

\sub{From spectral coordinates to the measured inequality}
Use multiplication coordinates for the continuous powers.
Write the spectral space as $L^2(S,\mu)$,
using disjoint copies for the multiplicity coordinates, and let $J$ be
the unitary onto it. One only needs the forward formula
$JU(t)x=p_tJx$. Indeed $\overline{p_t}Jx$ belongs to $L^2$ because
its modulus is that of $JU(t)x$. Pairing with $Jy$ shows that it
equals $JU(t)^*x$ almost everywhere. This also works in the presence
of a zero spectral subspace. If $D$ denotes the nonzero part of the spectrum,
extend $\ell$ by zero off $D$. For bounded measurable $a$ put
\[
       R(a)x=J^{-1}\big({\bf1}_D\,a\,Jx\big).
\]
The pointwise norm bound gives $\norm{R(a)}\le\norm a_\infty$ and
$\mathbf1_D^2=\mathbf1_D$ gives $R(ab)=R(b)R(a)$. Uniform limits of
measurable multipliers are measurable, so this is a representation
of a Banach algebra. The subspace at spectral value zero can be retained
in the state space. The positive-time formula kills this subspace.

For each sensor and each $x$, the scalar energy density is
$|\langle U(t)^*x,g\rangle|^2$. The local bound above makes its integral
finite. Tonelli gives
\[
 E_T(x)=\sum_{g\in G}\int_0^T|\langle U(t)^*x,g\rangle|^2\dd t
\]
first in the extended nonnegative reals. A finite upper frame bound
then implies summability in $\R$, even without an instantaneous Bessel
bound on $G$. This order of the two steps matters when the spectrum
accumulates at zero.

For invertible $A$ there is a second useful formulation. The chosen
logarithm $B$ is bounded, so $U(t)=e^{tB}$. The integrated upper
bound implies that $G$ is Bessel. Indeed
$D_b=b^{-1}\int_0^b U(t)\dd t$ tends to $I$ in norm. For small $b\le T$
it is invertible and Cauchy--Schwarz gives
\[
 \sum_{g\in G}|\langle x,D_b g\rangle|^2\le E_b(x)/b.
\]
Consequently $C:x\mapsto(\langle x,g\rangle)_{g\in G}$ is bounded
and $E_L(x)=\int_0^L\norm{Ce^{tB^*}x}^2\dd t$. This is exactly the
bounded-generator model checked in Appendix~\ref{formal}.

The corollary proves the stated normal reductive conjecture, with no reductivity
hypothesis needed for this choice of powers.

\subsection{Translation and a critical time}
\begin{prop}\label{th:circle}
There is a strongly continuous unitary group with a countable Bessel
family for which the frame property on $[0,L]$ holds exactly when $L>1/2$.
\end{prop}
\begin{proof}
Use $H=L^2(\R/\Z)$ with normalized Lebesgue measure. Define $U(t)g(x)=g(x-t)$ and let $G$ be an orthonormal basis of functions supported in $[0,1/2)$, extended by zero. Translations are strongly continuous, first on continuous functions by uniform continuity and then on $H$ by density and unitarity. By Parseval and Fubini,
\[
 E_L(f)=\int_0^1 |f(x)|^2\int_0^L
  {\bf1}_{[0,1/2)}(x-t\bmod 1)\dd t\dd x.
\]
For $L=1$ the weight is exactly $1/2$ everywhere. For $L<1/2$, every nonzero function supported in $(L+1/2,1)$ is missed. At $L=1/2$ the weight approaches zero near $1$, so no uniform lower bound holds there either. For $1/2<L\le1$, the intersection of two arcs gives a lower bound $L-1/2$.

Longer intervals contain a full period, and the upper bound is at most $L$.
\end{proof}

\begin{rem}[The logarithm matters]\label{rem:branch}
Even a normal operator with simple eigenvalues permits a counterexample if
one allows an unbounded measurable choice of argument. On the Fourier basis
$e_n$ of the preceding circle write $U(t)e_n=e^{-2\pi int}e_n$.
Choose distinct $\delta_n\in(0,1/8)$ tending to zero as $|n|\to\infty$,
let $De_n=\delta_ne_n$, and put $V(t)=U(t)e^{itD}$. Then $A=V(1)$ has
eigenvalues $e^{i\delta_n}$ and $V(t)$ is obtained using arguments
$\delta_n-2\pi n$ there. The value at the limit point $1$ is immaterial.
For the same sensors the difference of the analysis operators on $[0,1]$
has norm at most $\norm D$, by Parseval and $|e^{iu}-1|\le |u|$.
The original lower norm bound $1/\sqrt{2}$ therefore persists.
Fix $0<L<1/2$ and a unit vector $f$ supported in $(L+1/2,1)$.
The modulations $e_n f$ are all missed by the original short record.
They converge weakly to zero by the Riemann--Lebesgue lemma, so
$\norm{D(e_n f)}\to0$ by compactness. The perturbed records have norm
at most $L^{3/2}\norm{D(e_nf)}$ since $D$ commutes with $U(t)$. Thus even
this simple-spectrum example loses its lower bound on a short interval.
\end{rem}

\sub{A translation example on the line}\label{line}
There is also a direct two-window counterexample with no periodic
boundary. On $L^2(\R)$ let $W(t)f(u)=f(u+t)$ and
$Cf={\bf1}_{\R\setminus(0,2)}f$. Translation is a strongly continuous
unitary group. These vector observations are equivalent by Parseval to
the countable sensor family $g_j=C^*e_j$ for any orthonormal basis
$(e_j)$. The evolution acting on the sensors is $U(t)=W(-t)$, since
\[
 \sum_j|\langle f,W(-t)C^*e_j\rangle|^2
 =\sum_j|\langle CW(t)f,e_j\rangle|^2=\norm{CW(t)f}^2.
\]
The space is separable and any orthonormal basis is discrete, hence
countable.
The vector $f={\bf1}_{(1,2)}$ is a unit vector and $CW(t)f=0$ throughout
$[0,1]$. Yet for every $f$,
\[
 \norm f^2\le\int_0^4\norm{CW(t)f}^2\dd t\le4\norm f^2.
\]
Indeed $W(2)(f-Cf)$ is supported outside $(0,2)$ and has norm at most
$\norm{CW(2)f}$. Hence $\norm f^2\le
2(\norm{Cf}^2+\norm{CW(2)f}^2)$. Apply this to $W(t)f$ and integrate
for $0\le t\le2$. Contractivity gives the upper bound. In particular
the failure is possible for an orthogonal projection as sensor.

\begin{rem}[The endpoint on the line]
One can also obtain Proposition~\ref{th:circle} from this example.
How long does it take the last part of the signal to leave the
interval $(0,2)$? Write $F_f(t)=\norm{CW(t)f}^2$. For $L>2$,
integration of the same inequality over $[0,L-2]$ gives
\[
 \frac{L-2}{4}\norm f^2\le\int_0^L F_f(t)\dd t\le L\norm f^2.
\]
For $0<b<2$ choose a unit vector $f_b$ supported in $(b,2)$.
Its record vanishes on $[0,b]$. At the endpoint we still have
\[
             \int_0^2 F_{f_b}(t)\dd t\le 2-b.
\]
Letting $b$ tend to $2$ shows that a lower bound fails on every
interval $[0,L]$ with $0\le L\le2$. Finally, replace the group
acting on the sensors by $U(t)=W(-4t)$. The energy is now
$\tfrac14\int_0^{4L} F_f(t)\dd t$, and the critical time is $1/2$.
\end{rem}

\section{Which subsets of powers give a frame?}\label{annuli}
\begin{problem}[Powers and frames]
For an infinite single-generator Carleson frame, when is the sampled
orbit complete? In particular, characterize the sets
$\Lambda\subset[0,\infty)$ for which $(A^tg)_{t\in\Lambda}$ is a frame.
\end{problem}

The result of the preceding section suggests a related question. If an
arbitrarily short interval suffices for continuous observation, how
sparse can a discrete set of observation times be? In the diagonal
case the difficulty is already present for a single generating vector.
The eigenvalues approach the unit circle, and a time which is large
for one coordinate may still be quite small for the next.

Write $Ae_j=\lambda_je_j$ in an orthonormal basis, with distinct eigenvalues
in the open disk, $|\lambda_j|\to1$, and
\[
 \inf_j\prod_{k\ne j}
 \left|\frac{\lambda_j-\lambda_k}{1-\overline{\lambda_k}\lambda_j}\right|>0,
 \qquad |g_j|^2\asymp 1-|\lambda_j|^2 .
\]
These are the parameters of the classical orbit characterization
\cite{ACMT}. Krishtal and Miller \cite{KM} treat interleaving, including
variable offsets in the positive setting. For a short proof of the
one-sample-per-block result see Christensen, Hasannasab and Stoeva
\cite{CHS}. Krishtal, Mashreghi and Miller
\cite{KMM1,KMM2} study functional calculus and sufficient sampling
conditions involving the angular size of the spectrum.
For positive spectra, Krishtal and Miller
\cite[Theorem~1.3]{KMBlock} give a criterion for block diagonal
Carleson frames when the natural density of the sampling times
exists. Their result permits growing local counts. Here we assume
bounded local counts for the diagonal counting theorem and require
no density limit. We first give a
counting criterion that permits arbitrarily long gaps. We then give an
exact operator criterion which also keeps track of the phases.

Use counting measure on a set $\Lambda\subset[0,\infty)$. Infinitely many samples in a bounded interval violate the upper bound
on every mode with nonzero eigenvalue. Thus a frame forces local finiteness, even if countability was not assumed. Here is a geometric answer when
\[
 \#(\Lambda\cap [u,u+1])\le M\quad(u\ge0).
\]
This includes every subset of the nonnegative integers. The block test in \refpage{blocks} removes this restriction.

\begin{thm}[Counting at the decay scales]\label{th:annuli}

Suppose $\#(\Lambda\cap [u,u+1])\le M$ for every $u\ge 0$ and $0<\lambda_1<\lambda_2<\cdots\uparrow1$ form a Carleson sequence, $Ae_j=\lambda_j e_j$, and $|g_j|^2\asymp 1-\lambda_j^2$. Write $s_j=-\log\lambda_j$. Then $\{A^t g:t\in\Lambda\}$ is a frame if and only if some $0<a<b<\infty$ and $\eta>0$ satisfy
\[
 \boxed{\quad s_j\,\#\big(\Lambda\cap[a/s_j,b/s_j]\big)\ \ge\ \eta
          \quad\text{for all sufficiently large }j.\quad} \tag{1}
\]
\end{thm}

The constants are common to all large $j$. The test requires samples at the decay scales of the particular spectrum. A uniform additive gap bound would be stronger than necessary.

\begin{proof}
\emph{Upper bound and necessity.}

Take a single factor in the Carleson product. With $x=\lambda_j$ and
$y=\lambda_{j+1}$ this gives $y-x\ge\delta(1-xy)\ge\delta(1-x)$
for some fixed $0<\delta<1$. The inequalities
\[
 \log(x/y)\le (x-y)/y,\qquad -\log y\le(1-y)/y
\]
give $-\log y\le(1-\delta)(-\log x)$ on multiplying by
$1-\delta$ and $\delta$, respectively, and adding.
Write $q=\sqrt{1-\delta}<1$. Then $s_{j+1}\le q^2s_j$.
Also $\lambda_1s_j\le 1-\lambda_j^2\le 2s_j$. An invertible
diagonal change of coefficients reduces the frame question to
\[
 \sum_{t\in\Lambda}|f_c(t)|^2\asymp\sum_j|c_j|^2,\qquad
 f_c(t)=\sum_j c_j\sqrt{s_j}\,e^{-s_jt},
\]
for all finitely supported $c$. Indeed the upper bound on every
finite set of samples extends by density. The full analysis map is
then bounded, so the lower inequality extends as well.

Partition the time axis into unit intervals. For $u>0$,
\[
 u\sum_{t\in\Lambda}e^{-ut}\le Mu/(1-e^{-u})\le M(1+u).
\]
The absolute Gram entries are at most
$M(1+2s_1)\sqrt{s_i s_j}/(s_i+s_j)\le M(1+2s_1)q^{|i-j|}$.
Summing the rows proves the upper estimate. On the $j$th unit
coordinate a lower bound forces $s_j\sum_t e^{-2s_jt}\ge A_0>0$.
The part before $a/s_j$ is at most $M(a+s_j)$. After $b/s_j$,
bound one exponential by $e^{-b}$ and sum the other to obtain
$e^{-b}M(1+s_1)$. Choose $a$ small and $b$ large, then take $j$
large. The middle part is at most the left side of (1).
This proves necessity.

\emph{Choice of a central coefficient.}\label{compact}
Assume (1). Take finite $W_i\subset\Lambda\cap[a/s_i,b/s_i]$
of size at least $\eta/s_i$ for all sufficiently large $i$,
and take $W_i$ empty at earlier indices. No time occurs in more
than $P$ of these sets, since the rates decrease geometrically.
If there is no lower bound, for each integer $m\ge1$ we can find
a vector $c$ of finite support $S$, with $\sum_i|c_i|^2=1$, such
that every finite $T\subset\Lambda$ satisfies
\[
   (P+1)m\sum_{t\in T}|f_c(t)|^2<1 .
\]
Set $w_j=(1+j)^{-2}$ for $j\ge0$, $K=\sum_{j\ge0}w_j$ and
$D^2=3K+1$. For $j\in S$ define
\[
 U_j=w_j+\sum_{i\in S}w_{|i-j|}|c_i|^2,\qquad
 V_j=m\sum_{t\in W_j}|f_c(t)|^2 .
\]
The sums over $S$ are at most $3K$ for $U$ and strictly less than
one for $V$, by testing the finite union of the $W_j$. Hence some
$j=j_m\in S$ satisfies $U_j+V_j<D^2|c_j|^2$. In particular
\[
 |c_i/c_j|\le D(1+|i-j|),\quad
 m\sum_{t\in W_j}|f_c(t)/c_j|^2\le D^2,\quad
 mw_j|f_c(t)/c_j|^2\le D^2\quad(t\in\Lambda).
\]
For the last estimate use the singleton test and the term $w_j$ in
$U_j$. Pass to a subsequence on which $j$ is fixed or tends to infinity.

\emph{A nonzero limit.}
For $i\in S$ put $r_i=s_i/s_j$ and $d_i=(c_i/c_j)\sqrt{r_i}$.
These numbers depend on $m$. Rescale to obtain
\[
 F_m(z)=\frac{f_c(z/s_j)}{c_j\sqrt{s_j}}
        =\sum_{i\in S}d_i e^{-r_i z}.
\]
For $k=|i-j|$ either $r_i\le q^{2k}$ or $r_i\ge q^{-2k}$.
For $\epsilon>0$ both alternatives give
$\sqrt{r_i}e^{-\epsilon r_i}\le(1+\epsilon^{-1})q^k$,
using $u e^{-u}\le1$ in the second case. Thus
$\sum_i |d_i|e^{-\epsilon r_i}$ is bounded independently of $m$.
Local boundedness yields a subsequence converging uniformly on
compact subsets of the right half-plane to a holomorphic $F$.

To see that $F$ is nonzero, set $x_i=e^{-r_i}$ and $x_*=e^{-1}$.
The central term has $r_j=d_j=1$. All other $x_i$ are a fixed
positive distance from $x_*$, since $r_i\le q^2$ or $r_i\ge q^{-2}$.
For $P_n(x)=(1-(x-x_*)^2)^n$, some $\rho<1$ satisfies
$|P_n(x_i)|\le\rho^n$ off the centre. Consequently
\[
   \left|\sum_{i\in S} d_i x_i P_n(x_i)-e^{-1}\right|
        \le C\rho^n
\]
uniformly in $m$. For fixed $n$ the sum is a fixed linear combination
of $F_m(1),\ldots,F_m(2n+1)$. If $F$ vanished identically, passage
to the limit in $m$ would give $e^{-1}\le C\rho^n$ for every $n$.
This contradiction avoids the need to take limits of the individual
rates or their coefficients.

\emph{Escaping centres.} 

The measures $s_j\sum_{t\in W_j}\delta_{s_jt}$ on $[a,b]$ have mass at least $\eta$ and at most $M(b-a+2s_j)$. Each interval of length $\ell$ has mass at most $M(\ell+2s_j)$. The finitely many zeros of $F$ on $[a,b]$ can be covered by intervals carrying less than $\eta/2$ eventually. Outside them $|F_m|$ is bounded below. This contradicts $\int |F_m|^2\dd\mu_j\le D^2/m\to0$ for these measures $\mu_j$.

\emph{A fixed centre.} 

The singleton estimate with $w_j>0$ forces $F(s_jt)=0$ for all $t\in\Lambda$ with
$t>1$. Here $|F|\le K_0$ on the right half-plane by absolute
summability, since the left tail is finite. We give the finite
estimate behind the Blaschke argument. For every $x>0$ and every
finite set $E$ of positive real zeros larger than $x$,
\[
             |F(x)|\left(1+\sum_{v\in E}\frac{x}{v}\right)\le K_0.
\]
For a zero $v$ put $B_v(z)=(z-v)/(z+v)$. The inverse on the disk
is $w\mapsto v(1+w)/(1-w)$. Schwarz's lemma on the disk applied to
$F\circ B_v^{-1}$ shows that $F/B_v$, with the removable value
filled in, is again bounded by $K_0$. Division preserves all the
other zeros. Induction now gives the displayed inequality since,
for $s\ge0$,
\[
         \frac{v-x}{v+x}(1+x/v+s)\le 1+s .
\]
With $R=1/s_i$, each sufficiently distant window
$[aR,bR]$ gives at least $\eta R$ zeros $v=s_jt\le s_j bR$.
Choose successively disjoint windows beyond $x/s_j$ and $1$.
Each adds at least $\eta x/(s_j b)$ to the sum. This forces
$F(x)=0$ for every $x>0$. Analytic continuation contradicts the
nonzero central coefficient.
\end{proof}
\begin{ex}
Take the integer blocks $[4^k,2\cdot4^k]\cap\Z$ for $k\ge0$. Their
union leaves arbitrarily long gaps. For $R\ge1$ choose the smallest
$4^k\ge R$. Then $[R,8R]$ contains a full block with at least $R$
points, so (1) holds with $a=1$, $b=8$ and $\eta=1$. The number of
samples up to $2\cdot4^k$ equals $(4^{k+1}-1)/3+k+1$.
Dividing this count by $2\cdot4^k$ and then by $4^{k+1}-1$
gives limiting ratios $2/3$ and $1/3$, respectively. There are no
intervening samples. Thus the natural density does not exist.
\end{ex}

\sub{One time set, two positive spectra}\label{sec:sparse}
Let $R_1=4$, $R_{j+1}=R_j^2$ and set
\[
 \Lambda=\bigcup_{j\ge1}([R_j,2R_j]\cap\Z),\qquad
 \lambda_j=e^{-1/R_j},\quad \widetilde\lambda_j=e^{-1/R_j^{3/2}}.
\]
In each experiment take $|g_j|^2=1-|\lambda_j|^2$ with the corresponding
eigenvalues. Both lists are Carleson. Indeed, each list of rates
$s$ has $s_1\le1/4$ and $s_{j+1}\le s_j/4$. Since
$s/(1+s)\le1-e^{-s}\le s$, successive distances to one decrease
by a factor at most $5/16$. At index distance $d\ge1$ the
pseudohyperbolic factor is at least $(1-p^d)/(1+p^d)$ with $p=5/16$.
The product of these bounds squared is positive because $\sum_d p^d$
converges.

For the first spectrum, $a=1$, $b=2$ and $\eta=1$ work at every
scale. For the second, take any fixed $0<a<b$. Eventually
\[
   2R_j<aR_j^{3/2}<bR_j^{3/2}<R_{j+1}.
\]
The entire test window then falls in a gap. The first sampled orbit
is a frame and the second fails its lower bound. For instance,
with $R_j=256$ the first window $[256,512]$ contains 257 samples,
while even the enlarged second window $[2048,8192]$ contains none.
The argument uses the infinite sequence of gaps. A single empty
window would give no such conclusion.

\subsection{Arbitrary phases and clusters}\label{blocks}

Return to the general diagonal system at the start of this section. Fix the powers by an argument at each nonzero eigenvalue, and take $0^0=1$, $0^t=0$ for $t>0$. Let $v_j(t)=g_j\lambda_j^t$. Conjugating all the columns would give the same bounds. The following tests use only sums from $\Lambda$ and finite Hermitian matrices. Block sizes can grow. There is no claim that finitely many samples decide a general infinite problem.

\sub{Completeness without a stability assumption}\label{sec:complete}
One can test density separately, even when an upper frame bound fails.
Write $v(t)=A^tg$, and, for each finite $F\subset\Lambda$, let
$V_Fc=\sum_{t\in F}c_tv(t)$, $G_F=V_F^*V_F$ and
$b_{F,j}=V_F^*e_j$. The entries of $G_F$ are inner products of orbit
vectors, given by convergent series in the fixed spectral data. For
every coordinate $j$ the vector $b_{F,j}$ uses just that coordinate.

\begin{prop}[Spanning test]\label{prop:span}
The closed span of the orbit equals $H$ if and only if
\[
   \sup_{F\subset\Lambda\ {\rm finite}}
   b_{F,j}^*G_F^\dagger b_{F,j}=1\qquad\text{for every }j.
\]
Equivalently, for every $j$ and $\varepsilon>0$ there exist a finite
$F$ and coefficients $c$ for which
\[
 1+c^*G_Fc<2\Re(b_{F,j}^*c)+\varepsilon^2 .
\]
\end{prop}
\begin{proof}
The last inequality is precisely $\norm{e_j-V_Fc}<\varepsilon$ after
squaring. The basis is total, so this condition is necessary and
sufficient. For the first test note that $\ker G_F=\ker V_F$.
Thus $b_{F,j}\in\ran G_F$ and $c_0=G_F^\dagger b_{F,j}$ satisfies
the normal equations. The residual at $c_0$ is orthogonal to every
column of $V_F$ and has squared norm $1-b_{F,j}^*G_F^\dagger b_{F,j}$.
Taking the infimum proves the assertion, including linearly dependent
samples.
\end{proof}

\sub{Stable recovery from finite restrictions}

\begin{thm}[Finite rows and finite columns]\label{th:cuts}
Put $V_{F,n}=(v_j(t))_{t\in F,1\le j\le n}$ for finite
$F\subset\Lambda$. For arbitrary phases and arbitrary clusters, the
sampled family is a frame exactly when some $0<a\le B<\infty$ satisfy
\[
  V_{F,n}^{*}V_{F,n}\le BI_n\quad\text{for every }F,n,\qquad
  \forall n\ \exists F_n\quad V_{F_n,n}^{*}V_{F_n,n}\ge aI_n .
\]
One can take $F_n$ increasing. In the locally finite case they may be
initial pieces of the ordered time set. No infinite matrix entry needs
to be evaluated in any individual test.
\end{thm}
\begin{proof}
Conjugate the trial coefficients if needed. Each finite sum of squared
measurements is continuous. Under a frame lower bound $2a>0$, the
unit sphere in the first $n$ coordinates is covered by the open sets
where a finite sum exceeds $a$. A finite subcover and the union of its
sensor sets give $F_n$. Enlargement preserves the estimate. The upper
test follows by discarding terms.

Conversely, the finite upper inequalities extend by density to the
whole space, then to the sum by monotonicity. Thus the full analysis
map is bounded. Its norm is at least $\sqrt a$ on finitely supported
unit vectors by the lower tests, hence on the entire unit sphere.
\end{proof}
Equivalently, use arbitrary finite coordinate sets $S$. Each is
contained in a finite prefix, and one can extend coefficients by zero.
For a trial vector $x=\sum_{j\in S}c_j e_j$ the two expressions in the
comparison are
\[
 \sum_{t\in F}\left|\sum_{j\in S} c_j\langle e_j,v(t)\rangle\right|^2,
       \qquad \norm x^2=\sum_{j\in S}|c_j|^2 .
\]
Thus the compactness step takes place on a sphere in the subspace
spanned by those $e_j$. A more general test takes any dense trial set. One asks for a common finite witness on each compact
subset avoiding zero. Conversely it suffices to use singletons. To see
the extension without constructing the analysis map, let $Q_F$ be a
finite sum of squares and $d$ a trial vector with lower witness $F$.
Then
\[
 a\norm d^2\le Q_F(d)\le2Q_F(x)+2B\norm{d-x}^2.
\]
If no $F$ attained $(a/4)\norm x^2$ for a fixed nonzero $x$, letting
$d\to x$ would give a contradiction. The criterion includes the zero
eigenvalue. Its column forces $0\in\Lambda$ when that mode is present.

The next test replaces increasing coordinate prefixes by a fixed
number of adjacent blocks, at the cost of using full column inner products.

\begin{thm}[Adaptive blocks]\label{th:adaptive}
The sampled family is a frame if and only if the following three tests succeed.

\begin{enumerate}
\item Require $v_j\in\ell^2(\Lambda)$ for every $j$. Form $Q_{ij}=\sum_{t\in\Lambda}\overline{v_i(t)}v_j(t)$ and require $\sum_j |Q_{ij}|^2<\infty$ for each $i$. Failure of either requirement rules out a frame.
\item Number the modes from one. Put $n_0=0$, $n_1=1$ and recursively choose the least $n_{k+1}>n_k$ with
\[
 \sum_{i\le n_k}\ \sum_{j>n_{k+1}} |Q_{ij}|^2\le4^{-(k-1)},\qquad k\ge1.
\]
This is possible by step 1. Use consecutive blocks $B_k=(n_{k-1},n_k]\cap\N$. Require a finite $M\ge0$ with $\norm{Q_{B_k,B_k}}\le M$ for every $k$.
\item Let $\alpha_N$ be the infimum of the least eigenvalues of compressions to $N$ consecutive blocks. The final test is
\[
             \boxed{\ \exists N\ge1\qquad \alpha_N>2(M+6)/N.\ } \tag{2}
\]
\end{enumerate}
\end{thm}
\begin{proof}
A frame gives a bounded Gram operator on the coefficient space with a strictly positive lower bound. This implies steps 1 and 2, and (2) follows for large $N$. Conversely, each block at distance one has norm at most $M$ by Cauchy--Schwarz on the original columns. At distance $d\ge2$ the block from $B_i$ to $B_{i+d}$ has norm at most $2^{-(d-2)}$ by the tail test with $k=i+d-2$. Thus the block diagonals sum in operator norm, with upper bound $3M+4$.

For a finite vector $x$ in block coordinates, extend by zero to all integer block indices. Sum the window quadratic forms over all translates of $N$ blocks, dividing by $N$. A block pair at distance $d$ retains the factor $(1-d/N)_+$. This average is at least $\alpha_N\norm{x}^2$, since every coordinate occurs $N$ times. Partial windows at the left edge fit in the first full window. The difference from the original form has absolute value at most
\[
 \frac{2}{N}\left(M+\sum_{d\ge2}d\,2^{-(d-2)}\right)\norm{x}^2
 =\frac{2(M+6)}{N}\norm{x}^2.
\]
Here $\sum_i\norm{x_i}\norm{x_{i+d}}\le\norm{x}^2$. Subtracting proves a positive lower bound, which extends by density. These are exactly the orbit frame bounds after conjugating the test coefficients.
\end{proof}

\sub{From a block estimate to a frame}\label{sec:assembly}
We record the general form of the averaging step, since it also
applies to the next corollary. Suppose $x_i$ belongs to the $i$th
of a sequence of mutually orthogonal subspaces whose algebraic sum
is dense. Let $y_i$ be its vector of measurements in $\ell^2(\Lambda)$.
Assume for all pairs, including $i=j$, that
\[
 |\langle y_i,y_j\rangle|\le b_{|i-j|}\norm{x_i}\norm{x_j},\qquad
 b_d\ge0,\quad \sum_{d\ge0}(1+d)b_d<\infty .
\]
The subspaces may have different dimensions. Suppose that for
one $N\ge1$ every sum in $N$ consecutive blocks has lower squared
bound $a$. Then every finite sum satisfies
\[
 \left(a-\frac{2}{N}\sum_{d\ge1}d b_d\right)\sum_i\norm{x_i}^2
 \ \le\ \norm{\sum_i y_i}^2
 \ \le\ \left(2\sum_{d\ge0} b_d\right)\sum_i\norm{x_i}^2 .
\]
Indeed a pair at distance $d$ occurs in $(N-d)_+$ right-endpoint
windows. Losing at most $d$ copies costs at most
$d b_d(\norm{x_i}^2+\norm{x_j}^2)/2$ for this ordered pair.
Summation and division by $N$ prove the lower estimate. The same
row estimate without $d$ proves the upper one. Each measurement
coordinate is continuous, hence the bounded extension agrees with
the prescribed measurements everywhere. A positive left constant
therefore gives a frame. Conversely a frame supplies a lower bound
on every window, and the penalty tends to zero as $N$ grows.
In (2) one uses $b_0=b_1=M$ and $b_d=2^{-(d-2)}$ for $d\ge2$.
Counting the diagonal only once gives the stated sharper upper bound.

The sharpest test uses the supremum of the diagonal norms as $M$.
Allowing any common upper bound is equivalent, since decreasing $M$
only lowers the threshold. Likewise one may replace $\alpha_N$ in
the strict test by any certified lower bound that clears the threshold.
This is the quadratic-form version used in the formal proof.

The test works with a single finite number of consecutive blocks for each
successful system. The definition of those blocks and the infimum over all
positions still involve the entire infinite data set. In particular the test
is spectral. A count insensitive to arguments cannot suffice for the whole
class. To see this, take eigenvalues $r,-r$ with $0<r<1$ and append a
positive tail approaching one, avoiding $r$. This is a
Carleson sequence. Indeed the positive tail $\lambda_j=1-2^{-j}$
has pairwise factors bounded below by $(1-2^{-d})/(1+2^{-d})$ at index
distance $d$, and the infinite product of these bounds is positive.
Adjoining two distinct interior points preserves separation since the tail
satisfies the Blaschke sum. At even integer times the two columns are
proportional. Replace $-r$ by $ir$. The squared eigenvalues are now
$r^2,-r^2$ and $(1-2^{-j})^2$. The tail remains Carleson since the
successive boundary distances have ratio at most $7/12$ for $j\ge1$,
so the preceding product argument applies. The two added points are
distinct from each other and from the tail. Also
$1-|\lambda|^4\asymp1-|\lambda|^2$, so the orbit characterization for
$A^2$ gives a frame at all even nonnegative integers. Both experiments
have identical radii and identical sampling times.

\subsection{A fixed number of modes}\label{width}

Assume $s_j=-\log|\lambda_j|$ are finite, nonincreasing and $s_{j+m}\le s_j/2$ for some fixed integer $m\ge1$. This includes positive Carleson spectra and self-adjoint Carleson spectra with zero omitted, with both signs allowed. Indeed, each sign separately has the geometric decrease proved in \refpage{annuli}. A union of two such lists has uniformly bounded counts in each interval $(s/2,s]$.

Normalize $v_j(t)=\sqrt{s_j}\,e^{-s_jt+i\theta_jt}$, again by an invertible diagonal change. Arbitrary clusters of sampling times are allowed. Define
\[
 H(u)=\sum_{t\in\Lambda}e^{-ut},\quad D=\sup_j s_j H(2s_j),\quad
 b_d=\begin{cases}
 D & 0\le d<m,\\
 e^{1/2}D\,2^{-\lfloor(d-m)/m\rfloor/2} & d\ge m.
 \end{cases}
\]

\begin{cor}[Fixed width]\label{cor:width}

Require $D<\infty$. Let $\alpha_N$ now be the infimum of the least eigenvalues of the normalized Gram matrices on $N$ consecutive \emph{individual} indices. The remaining frame condition is
\[
             \exists N\ge1\qquad \alpha_N>\frac{2}{N}\sum_{d\ge1}d b_d . \tag{3}
\]
\end{cor}

In particular one width, tested uniformly along the spectrum, suffices. If there is one zero eigenvalue, first require $0\in\Lambda$ and apply the nonzero-mode criterion to $\Lambda\setminus\{0\}$. Indeed the row at zero recovers the missing scalar after the other coordinates are known. Conversely, on any vector of other coordinates one can choose that scalar to cancel the zero-time row, proving necessity.

\begin{proof}
For $j-i=d<m$, Cauchy--Schwarz gives $|Q_{ij}|\le D$. For $d\ge m$ let $u=s_i$, $v=s_{i+m}\le u/2$, $w=s_j\le v$. Put $p=(u-2v)/(2(u-v))$, so that $0\le p\le1/2$ and
$2pu+2(1-p)v=u$. A pointwise estimate already gives the desired
constant. In fact, for $t\ge0$,
\[
 \begin{split}
  \sqrt{uw}\,e^{-(u+w)t}
  &\le e^{1/2}\sqrt{w/v}
    \left(pu e^{-2ut}+(1-p)v e^{-2vt}\right).
 \end{split}
\]
To check it, apply the convexity of the exponential to $\log u-2ut$
and $\log v-2vt$ with weights $p,1-p$. The loss in replacing their
weighted geometric mean by $\sqrt{uv}\,e^{-ut}$ is
\[
 \exp\!\left((1/2-p)\log(u/v)\right)
 =\exp\!\left(\frac{v\log(u/v)}{2(u-v)}\right)\le e^{1/2},
\]
by $\log x\le x-1$. Finally $e^{-wt}\le1$. Sum the pointwise estimate
over any finite sample set. Each of the two diagonal energies is at
most $D$. Taking suprema gives $|Q_{ij}|\le e^{1/2}D\sqrt{w/v}$,
and iterating the ratio condition bounds this by $b_d$.
The absolutely summable diagonals give the upper bound. Repeating the averaging proof of (2) with these diagonals proves (3). The converse follows since $\sum d b_d$ is finite.
\end{proof}

\section{What can be recovered from a nearly periodic source?}\label{period}
\begin{problem}[Source recovery]
For an unknown starting state, when can an asymptotically periodic input
be recovered? How does a small persistent error affect recovery? Which
features carry over to continuous time?
\end{problem}

For constant and periodic inputs, frame conditions arise from the steady
response at the active frequencies \cite{Stationary,Periodic}. We separate
three targets. The first is a limiting period, the second is a nominal
period with a prescribed error tolerance, and the third is the entire input
including the transient. Already in dimension two these are different
inverse problems.

\subsection{A limiting period}

Let $x_{n+1}=Ax_n+B w_n$, $y_n=Cx_n$, where $r(A)<1$, $C:H\to Y$ is bounded and $B:W\to H$ is the inclusion of the source space, or any bounded injection. The starting state is unknown. Write $w_n=p_{n\bmod N}+r_n$ with $p\in W^N$. Use unitary discrete Fourier transforms with negative sign in the forward transform. Set
\[
 z_s=e^{2\pi i s/N},\quad H_s=C(z_s I-A)^{-1}B,\qquad
 \alpha=\min_{s<N}\inf_{\norm v=1}\norm{H_sv}.
\]

Here and below $H,W,Y$ are Hilbert spaces, $W\ne\{0\}$, and $N\ge1$.
Let $M_N(Y)$ be the space of sequences whose $N$ residue subsequences
converge in $Y$, with norm $\sup_{n\ge0}\norm{y_n}$.
Equip $W^N$ with the Hilbert product norm.
\begin{thm}[Periodic profile]\label{th:period}

When $r_n\to0$, a bounded linear decoder from $M_N(Y)$ to $W^N$ recovers $p$ for all starts and inputs if and only if $\alpha>0$.

If $\alpha>0$, the optimal decoder norm is $\sqrt{N}/\alpha$.
\end{thm}

\begin{proof}
Choose $\norm{A^k}\le M\rho^k$ with $0<\rho<1$, which is possible by the spectral radius formula. The periodic state is
\[
 X_n=\sum_{k\ge0} A^k Bp_{(n-1-k)\bmod N},\qquad
 \widehat X_s=(z_s I-A)^{-1} B\widehat p_s .
\]
Subtracting the two recursions gives
\[
 x_n-X_n=A^n(x_0-X_0)+\sum_{k=0}^{n-1}A^k B r_{n-1-k}.
\]
Split the sum into a fixed finite number of recent lags and a uniformly small geometric tail. This proves convergence to zero. Form $d_j=\lim_{\ell\to\infty}y_{\ell N+j}=CX_j$. The reconstruction is
\[
 (y_n)\ \longmapsto\ (d_j)_{j<N}\ \xrightarrow{\ \mathcal F_N\ }\ 
 (\widehat d_s)_{s<N}\ \longmapsto\ (H_s^\dagger\widehat d_s)_{s<N}
 \ \xrightarrow{\ \mathcal F_N^{-1}\ }\ p .
\]
Here $H_s^\dagger=(H_s^*H_s)^{-1}H_s^*$ and the decoder norm is at most $\sqrt N/\alpha$. Necessity follows by taking the exact single mode $w_n=z_s^n v$ and starting in its periodic state. The data norm is $\norm{H_s v}$, whereas the target norm is $\sqrt N\norm v$.
\end{proof}
Equivalently, for any $K\ge0$ a decoder of norm at most $K$ exists
exactly when
\[
       \sqrt{N}\,\norm w\le K\norm{H_s w}
       \qquad (s=0,\ldots,N-1,\ w\in W).
\]
Taking the infimum over unit vectors gives the stated optimum.
No unit vector need attain the infimum.

\begin{rem}
The residue limits are time coordinates. The inverse transfer maps
operate on Fourier coordinates. For $N=2$, $Ae_1=e_2$, $Ae_2=0$,
$W=\C e_1$, $B$ inclusion, $C=I$ and constant input $e_1$, both state
rows are $(1,1)$. The space for $z_1=-1$ is spanned by $(-1,1)$.
The second time row lies outside that space, whereas its corresponding
Fourier coefficient is zero. This explains why taking the Fourier
transform first is essential.
\end{rem}
\subsection{One period as a single step}\label{sec:lift}
A different test avoids diagonalization and works with the same
operators in either time regime. Let $X$ be a Banach state space,
$P$ a Banach space of input blocks and $Y$ a Hilbert space of records
over one block. With bounded linear maps write
\[
 x_{j+1}=Sx_j+B_0u_j,\qquad y_j=C_0 x_j+D_0u_j,\qquad
 \norm S<1,\qquad u_j\longrightarrow p\in P .
\]
\begin{thm}[A block criterion for the limiting input]\label{th:lift}
For $K\ge0$ the following are equivalent.
\begin{enumerate}
\item There is a bounded linear $R:Y\to P$ with $\norm R\le K$ such
that for every start and every convergent input the output blocks
converge and $R(\lim_j y_j)=p$.
\item Whenever $z=Sz+B_0p$, one has
$\norm p\le K\norm{C_0 z+D_0p}$.
\end{enumerate}
\end{thm}
\begin{proof}
Use a constant input and start at $z$ to prove necessity. For
sufficiency the contraction $z\mapsto Sz+B_0p$ has a unique fixed
point $Zp$. Uniqueness and linearity of the equation give linearity
of $Z$. For general trajectories,
\[
 \norm{x_{j+1}-Zp}\le
 \norm S\norm{x_j-Zp}+\norm{B_0(u_j-p)}.
\]
Iteration on a suffix where the last term is at most
$(1-\norm S)\varepsilon$ gives $\limsup_j\norm{x_j-Zp}\le\varepsilon$.
Thus $y_j\to (C_0Z+D_0)p$. The inverse bound in the second assertion
gives a decoder on all of $Y$ by Theorem~\ref{th:bounded} below.
\end{proof}
For discrete time group $mN$ steps, choosing $m$ so that
$\norm{A^{mN}}<1$. Take $x_j$ at the block start. The map $B_0$
sums $A^{mN-1-i}Bu_i$ in the block, $C_0$ stacks $CA^i$, and the
$i$th row of $D_0$ is $\sum_{\ell<i}CA^{i-1-\ell}Bu_\ell$.
For continuous time group an integer number of periods of total length
$b$ with $\norm{T(b)}<1$. With bounded $B,C$, take for instance
$L^2$ input and output blocks and set
\[
 \begin{aligned}
 S&=T(b), & B_0u&=\int_0^b T(b-s)Bu(s)\dd s,\\
 (C_0x)(t)&=CT(t)x,& (D_0u)(t)&=\int_0^t CT(t-s)Bu(s)\dd s.
 \end{aligned}
\]
On $[0,b]$ strong continuity and the uniform boundedness principle
give $M=\sup_t\norm{T(t)}<\infty$. For $x_n\to x$ and $t_n\to t$,
\[
 \norm{T(t_n)x_n-T(t)x}\le M\norm{x_n-x}+\norm{T(t_n)x-T(t)x}.
\]
This proves joint continuity. Extend the family constantly past the endpoints.
The kernel $\mathbf{1}_{s\le t}T(t-s)Bu(s)$ is strongly measurable in
$(t,s)$. Its integral in $s$ has norm at most
$M\norm B\sqrt b\,\norm u_{L^2}$ for every $t$ in the block.
At $b$ this proves the estimate for $B_0$. Applying $C$ and taking the
$L^2$ norm gives $\norm{D_0}\le bM\norm C\norm B$.
Also $\norm{C_0}\le\sqrt b M\norm C$.
The same construction works on a closed subspace of limiting profiles.
If the blocks have a smaller nominal period, one may either keep
the whole repeated block or restrict the test of the inverse bound to
that repeated subspace. In the latter case, vanishing off-subspace
input errors still disappear by the same estimate. This is a test in
the specified block norms. In particular it does not change the
supremum-norm constant in Theorem~\ref{th:period}.

\subsection{A nominal period}

If $\limsup\norm{r_n}\le\eta$ and additive measurement errors have limsup norm $\le\sigma$, the same decoder applied to the $\ell$th complete block, without taking limits first, satisfies
\[
 \limsup_{\ell\to\infty}\norm{\widetilde p_\ell-p}_{W^N}
 \le\frac{\sqrt N}{\alpha}\left(\sigma+\frac{\norm C M\norm B}{1-\rho}\eta\right).
\]
The bound follows by the same tail split. Exact recovery of a declared nominal $p$ is impossible for $\eta>0$ without a selection rule. Even $w=0$ permits a nonzero constant $p$ canceled by $r=-p$. A small one-period difference alone need not imply proximity to a single periodic profile over infinite time.

For instance, $w_n=e^{i\sqrt{n}}v$ has $\norm{w_{n+N}-w_n}\to0$ for
each $N$, but has no limiting period when $v\ne0$. Rounding $(2\pi j)^2$
and $((2j+1)\pi)^2$ to multiples of $N$ exhibits two limits on one residue.
Even a uniform bound on the differences can be made arbitrarily small
by starting this sequence sufficiently late.

\subsection{All samples of the input}\label{transient}
\begin{ex}[A transient hidden by the initial state]

Take $A(a,b)=(b,0)$, $Bu=(u,0)$ and $C(a,b)=a$. Then $A^2=0$ and $H(z)=1/z$ on the unit circle. Every periodic profile is well conditioned. Nevertheless the zero trajectory and
\[
 x_0=(0,1),\quad w_0=-1,\quad w_n=0\ (n>0),\quad x_n=0\ (n>0)
\]
give the same observations for all time. The first input is lost even with noiseless infinite data and a transient supported at a single instant.
\end{ex}

\begin{thm}[One-sided filter criterion]\label{th:filter}

Retain $r(A)<1$ and complex Hilbert spaces. Fix $K\ge0$.
There is a linear decoder of norm at most $K$ on all of $M_N(Y)$
with values in $\ell^\infty(\N_0,W)$ that recovers every sample of
every $w\in M_N(W)$ for every start if and only if there are
operators $L_j:Y\to W$ with
\[
 \begin{gathered}
 \sup_{m,\ \norm{y_j}\le1}\norm{\sum_{j=0}^{m}L_j y_j}\le K,\qquad
 \sum_{j\ge0} L_j C A^j=0,\\
 \sum_{j\ge k+1} L_j C A^{j-1-k}B=
 \begin{cases}I_W& k=0,\\0&k\ge1.\end{cases} \tag{4}
 \end{gathered}
\]
\end{thm}

\begin{proof}
We first check the domain of the proposed decoder. Gelfand's formula
gives $\norm{A^j}\le q^j$ for all sufficiently large $j$ and any
$r(A)<q<1$. In particular $S_A=\sum_{j\ge0}\norm{A^j}<\infty$.
Extend $w$ by zero to negative indices. Then
\[
 x_n=A^n x_0+\sum_{j\ge0} A^jB w_{n-1-j}.
\]
At each $n$ the sum is finite. Along $n=mN+r$, each delayed input
converges to the corresponding residue limit, since for fixed $j$
we can shift $m$ by an integer to obtain a nonnegative offset.
The majorant $\norm{A^j}\norm B\norm w_\infty$ is summable, so each
state residue converges. Boundedness follows from the same estimate
and the free response. Thus $y\in M_N(Y)$.

Apply the first coordinate of a decoder to data supported at $j$
to define $L_j$. Finite sums of these data have norm at most one
when all their entries do, proving the bound in (4). On $c_0(Y)$
finite truncations converge in norm. With zero input, the resulting
output $CA^jx_0$ tends to zero. A single input $v$ at time $k$ from
the zero start gives zero through $k$ and $CA^{j-1-k}Bv$ thereafter,
again tending to zero. Applying the first decoder coordinate to
both experiments proves the equations pointwise. Since
$\norm{L_j}\le K$ and $S_A<\infty$, the series also converge in
operator norm.

For sufficiency one can obtain norm convergence directly. For a finite
set $S$ of indices put
\[
 \delta(S)=\sup\left\{\left\|\sum_{j\in F}L_j y_j\right\|:
          F\text{ finite},\ F\cap S=\varnothing,\ \norm{y_j}\le1\right\}.
\]
The prefix bound applies to every finite set by padding with zeros.
We claim $\inf_S\delta(S)=0$. Otherwise each finite set can be avoided by
a new block with output $v$ of norm at least some fixed $\delta>0$.
Given the accumulated output $u$, choose the sign of the new block
so that
\[
 \max\{\norm{u+v}^2,\norm{u-v}^2\}
       \ge \norm u^2+\norm v^2.
\]
After $n$ disjoint blocks we have $n\delta^2\le K^2$, a contradiction.
This argument works in real and complex Hilbert spaces.

It follows that $D(y)=\sum_{j\ge0}L_j y_j$ converges in norm on every
bounded sequence and is an operator-norm limit of finite rows.
In particular, if two records bounded by $R$ agree on $S$, their
decoded values differ by at most $2R\delta(S)$. This estimate supplies
the passage from impulse tests to general sources. Truncate the source
after time $m$, keeping the same initial state. At fixed times the
records eventually agree. They are bounded uniformly in $m$ by
\[
 \norm C\left(\sup_j\norm{A^j}\,\norm{x_0}
            +\norm B\,\norm w_\infty\sum_{j\ge0}\norm{A^j}\right),
\]
which is finite by $r(A)<1$. Each truncated record is the sum of the
free response and finitely many impulse responses. Hence its decoded
value is $w_0$ by (4), and the estimate gives the same result for the
full record. Restart at each $x_n$ to obtain $w_n$. The rule
$y\mapsto(D((y_{n+j})_{j\ge0}))_{n\ge0}$ has norm at most $K$ on all
bounded records.
\end{proof}

The limiting profile of the decoded record can be read directly.
If $p_r=\lim_{m\to\infty}y_{mN+r}$ for every $r\ge0$, then
\[
 \lim_{m\to\infty}\sum_{j\ge0}L_j y_{mN+r+j}
       =\sum_{j\ge0}L_j p_{r+j}.
\]
Indeed both arrays have entries bounded by $\norm y_\infty$.
On a fixed finite set convergence follows from continuity of the
$L_j$. The norm of the remaining difference is at most
$2\norm y_\infty\delta(S)$ for the finite set $S$ chosen above.
Consequently the decoder maps $M_N(Y)$ into $M_N(W)$ with the same
bound $K$. This argument uses uniform control of tails of the row.
It requires no summability assumption on the sequence
$(\norm{L_j})_j$. The finite approximation argument also applies to
the blocks in \S\ref{sec:lift} when their free and impulse columns
satisfy the same test and bound.

\smallskip\noindent\textit{Why the period drops out of full recovery.}
The norm bound for recovering \emph{every sample} has a consequence
that distinguishes this problem from profile recovery.
If a decoder of norm at most $K$ works for one positive period $N$,
a single decoder of the same norm bound recovers every bounded input,
even one with no limiting profile. It preserves $M_P$ for every
positive integer $P$. Conversely, existence on all bounded records
implies existence for any prescribed period by restriction. Hence
the set of admissible norm bounds for full recovery is independent
of the period.

Indeed (4) contains no period. Its necessity uses only zero and
single-impulse inputs, which belong to every $M_P$. The response
estimate in the proof of Theorem~\ref{th:filter} still bounds all
observations of a bounded input. Applying the same shifted row $D$
and the residue-limit formula proves both assertions. For every
perturbed bounded record $\widetilde y$ one also gets
\[
       \norm{D\widetilde y-w}_\infty
             \le K\norm{\widetilde y-y}_\infty .
\]
This conclusion requires correctness on the entire transient.
For a decoder of just the limiting profile, impulse tests return
zero and the argument no longer gives (4).

\begin{cor}[Finite filters]\label{cor:finite}

If $Q_0=Q_{m+1}=0$, $L_jC=Q_j-Q_{j+1}A$ and $Q_{j+1}B={\bf1}_{j=0}I_W$ for $0\le j\le m$, direct telescoping gives $w_n=\sum_{j=0}^m L_jy_{n+j}$. With full state observations and $B=I$, this is $x_{n+1}-Ax_n$.
\end{cor}
\begin{proof}
Multiply $x_{n+j+1}=Ax_{n+j}+Bw_{n+j}$ by $Q_{j+1}$ and rearrange to
obtain $L_j y_{n+j}=Q_jx_{n+j}-Q_{j+1}x_{n+j+1}
+Q_{j+1}Bw_{n+j}$. Summing cancels the state terms.
\end{proof}

\subsection{Almost-periodic profiles in discrete and continuous time}\label{common}

Consider the closure in the uniform norm of finite sums of allowed harmonics with coefficients in $W$. This is a Bohr almost-periodic profile space. In discrete time use frequencies in any closed subset $K$ of the circle. In continuous time start with a compact $K\subset\R$, exponentially stable $C_0$-semigroup $T(t)$ with generator $G$, and bounded $B,C$. Observe the entire continuous output, or a dense set with continuous interpolation. The applicable transfer functions are
\[
 H_d(\theta)=C(e^{i\theta} I-A)^{-1}B,\qquad
 H_c(\omega)=C(i\omega I-G)^{-1}B .
\]

\begin{lem}[Returning to the same two values]\label{lem:return}
Let $p,q$ be Bohr almost-periodic profiles on $\Z$ or $\R$, with values
in a metric space. If $d(p(t),q(t))\le D+\varepsilon$ eventually for
each $\varepsilon>0$, then $d(p(t),q(t))\le D$ for all $t$.
\end{lem}
\begin{proof}
Color the shifts with finitely many colors so that two shifts of the
same color give translates within $\varepsilon$ uniformly, for both
profiles. This follows from total boundedness of the two sets of
translates by covering each with balls of radius $\varepsilon/2$ and
using pairs of colors. Pick one representative per occupied color.
Fix $t$. For arbitrarily large $i$, let $j$ be the representative of
its color and put $s=t-j+i$. The representatives are bounded, so $s$
can be taken arbitrarily large. Evaluate the two translation estimates
at $t-j$. Each profile at $s$ is within $\varepsilon$ of its value at
$t$. Thus $d(p(t),q(t))\le D+3\varepsilon$, as required.
\end{proof}
Consequently two profiles fitting a common tail to limiting errors
$a,b$ differ uniformly by at most $a+b$. The record being fitted need
only exist on the positive half-line. An arbitrary extension to negative
times has no effect on the conclusion.

\begin{figure}[htbp]
\centering
\wolframfigure{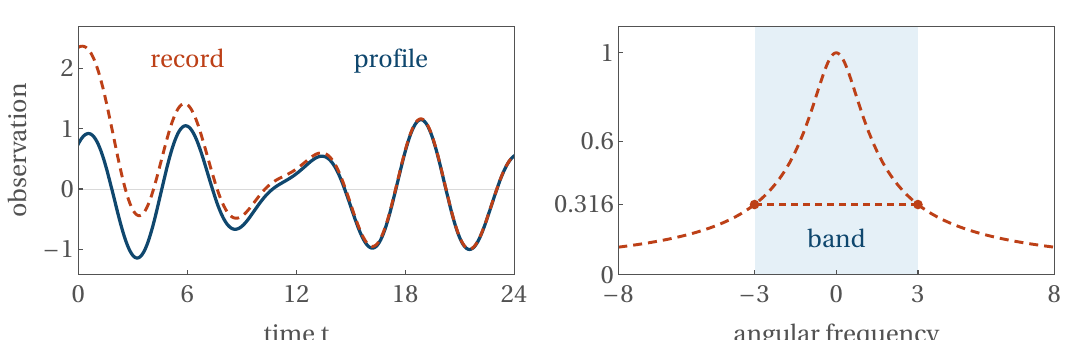}
\caption{The two steps in the recovery of a profile. On the left,
$y(t)=p(t)+1.6e^{-t/4}$ for $t\ge0$, where
$p(t)=0.75\cos t+0.4\sin(\sqrt2\,t)$. On the right, the transfer
function $H(\omega)=(1+i\omega)^{-1}$ has minimum modulus
$1/\sqrt{10}$ on the shaded interval $[-3,3]$.}
\label{fig:profile}
\end{figure}

It is instructive to read Figure~\ref{fig:profile} from left to right.
How does one distinguish the recurrent part of the observation from
the contribution of the initial state? Once this has been accomplished,
can one invert the response on precisely the frequencies that occur?
In the scalar example the loss of a uniform lower bound as the band
increases is already apparent. The following result separates the two
issues for operator-valued transfer functions.

\begin{thm}[Transfer on a compact frequency set]\label{th:transfer}

Let $K$ be nonempty and let $p$ belong to the corresponding profile
space. Suppose that the input $u$ and the observations $y$ are bounded
and, in continuous time, continuous. Allow an arbitrary initial state
and assume that $u-p$ and $y-Cx$ tend to zero at $+\infty$, where
$x$ is the state driven by $u$. The following conditions are equivalent.
\begin{enumerate}[label=\textup{(\roman*)}]
\item The map from attainable observations to $p$ is well defined and
Lipschitz in the supremum norm.
\item A bounded linear map on the space of sums of almost-periodic
records and terms tending to zero at $+\infty$ recovers $p$.
\item The transfer function satisfies
\[
             \inf_{\omega\in K,\ \norm v=1}\norm{H(\omega)v}>0. \tag{5}
\]
\end{enumerate}
\end{thm}
\begin{proof}
Let us first see which part of the observation depends on the
initial state. Extend $u$ to negative times by its value at zero.
The bounded responses on the whole time axis are, respectively,
\[
 X_u(n)=\sum_{m\ge0}A^m B u(n-1-m),\qquad
 X_u(t)=\int_0^\infty T(s)B u(t-s)\dd s .
\]
Both maps are bounded in the uniform norm. In the first case use
$r(A)<1$. In the second, strong continuity and exponential stability
suffice for the vector integral. Splitting the latter at $s=t$ gives,
for $t\ge0$,
\[
             x(t)-X_u(t)=T(t)(x_0-X_u(0)).
\]
The corresponding difference in discrete time is $A^n(x_0-X_u(0))$.
Both tend to zero. By dominated convergence $X_u-X_p$ also tends
to zero. Consequently the observations differ from $CX_p$ by a
term tending to zero.

For a single harmonic the discrete multiplier follows by summing
the geometric series. In continuous time put
\[
             R_\omega z=\int_0^\infty e^{-i\omega s}T(s)z\dd s.
\]
The use of a possibly unbounded generator merits a word of explanation.
For $h\ge0$ the semigroup law gives
\[
 T(h)R_\omega z=e^{i\omega h}
   \left(R_\omega z-\int_0^h e^{-i\omega s}T(s)z\dd s\right).
\]
Taking the right derivative at zero shows that $R_\omega z$ belongs
to the domain of $G$ and $GR_\omega z=i\omega R_\omega z-z$.
Since $R_\omega$ commutes with $T(h)$, differentiation for
$z\in D(G)$ also gives $R_\omega(i\omega I-G)z=z$. Hence the
response to $e^{i\omega t}v$ is observed as
$e^{i\omega t}H_c(\omega)v$. In particular, (i) implies (iii) by
comparing this record with zero, taking the initial state on the
bounded response. The same argument applies in discrete time.

It remains to prove that (iii) implies (ii), since (ii) implies (i).
By uniform approximation the function $CX_p$ is almost periodic.

An almost-periodic function $f$ has $\norm f_\infty=\limsup_{t\to+\infty}\norm{f(t)}$, since almost periods return any value arbitrarily far out. For finite sums this follows by simultaneous recurrence on a compact torus, then by uniform approximation. Thus the map $f+r\mapsto f$ for $r\to0$ is well defined, linear and contractive. Apply it to the observations first.

The identity $(I+i(\nu-\omega)R_\omega)R_\nu=R_\omega$
gives smooth dependence in operator norm near each frequency. In
discrete time this follows directly by inversion. At $\omega_0\in K$ choose a bounded left
inverse $D$ of $H(\omega_0)$. Then $D H(\omega)$ is invertible near
$\omega_0$ and
\[
              L_{\omega_0}(\omega)=(D H(\omega))^{-1}D
\]
is smooth there. Choose a relatively compact open neighborhood $O$ of
$K$ and take the local neighborhoods inside $O$. Add the complement
of $K$ to the cover, using the zero map there. A smooth partition of
unity gives a smooth, compactly supported $L$ vanishing outside $O$.
At each frequency in $K$, every contributing map is a left inverse.
Their convex combination therefore satisfies $L(\omega)H(\omega)=I$.

In continuous time use frequencies $\xi=\omega/(2\pi)$ for the
Fourier transform. The function $\xi\mapsto L(2\pi\xi)$ is a Schwartz
function with values in bounded operators. Its inverse transform $F$
is Schwartz and hence integrable in operator norm. Convolution
\[
          (Dy)(t)=\int_{\R}F(s)y(t-s)\dd s
\]
is bounded on bounded continuous records, with operator norm at most
$\int\norm{F(s)}\dd s$. Substituting one harmonic gives
$D(e^{i\omega\,\cdot}H(\omega)w)(t)=e^{i\omega t}w$.
Linearity and continuity extend the identity to the uniform closure
of the observed and source pairs.

In discrete time lift the allowed frequencies to a compact set
$E\subset[0,1]$ in cycles per sample. Use the same construction on
$E\cup(E-1)$ with the periodic transfer $H_d(2\pi\xi)$. Denote the
resulting left inverse by $J$. Take a smooth transition $\chi$ from
zero on $(-\infty,0]$ to one on $[1,\infty)$. Put
\[
 P(\xi)=[\chi(\xi+1)-\chi(\xi)]J(\xi),\qquad
 P_n=\int_{\R} P(\xi)e^{-2\pi i n\xi}\dd \xi.
\]
The coefficients are absolutely summable since $P$ is smooth with
compact support. Poisson summation, applied after testing against
vectors, gives for $\xi\in E$
\[
  \sum_{n\in\Z} e^{2\pi i n\xi}P_nH_d(2\pi\xi)
     =\sum_{m\in\Z}P(\xi+m)H_d(2\pi\xi)=I.
\]
Only $m=0,-1$ can contribute. Their weights sum to one, including at
the endpoints. Thus $\sum_n P_n y(j+n)$ recovers the source on every
allowed harmonic and hence on uniform limits.
\end{proof}

\noindent\emph{How late may one begin to observe?}
Fix $b\ge0$. In continuous time let $D$ be dense in $[b,\infty)$.
In discrete time let $D$ contain every integer from $b$ onwards.
The best Lipschitz constant in Theorem~\ref{th:transfer} is unchanged
if one measures the difference of records only on $D$. Indeed, for
each observation $y$ put $y_b(t)=y(\max\{t,b\})$. This changes
the record by a term vanishing for $t\ge b$, and hence leaves the
limiting profile unchanged. For continuous records,
\[
 \norm{y_b-z_b}_\infty=\sup_{t\ge b}\norm{y(t)-z(t)}
                     =\sup_{t\in D}\norm{y(t)-z(t)} .
\]
In discrete time the middle quantity is at most the last. Apply
the original bound to $y_b,z_b$. The converse follows by restriction.

\begin{rem}

If $K$ is unbounded in continuous time, even $T(t)=e^{-t}I$, $B=C=I$ gives gain $(1+\omega^2)^{-1/2}$ on a unit harmonic. More generally $H_c(\omega)v\to0$ for each fixed $v$ by the vector-valued Riemann--Lebesgue lemma. Uniform sup-norm stability on unrestricted frequencies fails. Equal-step sampling creates an additional aliasing obstruction.

Indeed, at step $h$, two scalar harmonics
with frequencies differing by $2\pi/h$ give the same samples after
compensating their nonzero gains in the scalar example.
\end{rem}

\subsection{A sharp continuous-time error bound}\label{sec:continuous}
The failure of Lipschitz stability at high frequencies leaves a
quantitative question. What does a smoothness bound buy even in the
simplest continuous model?
\begin{thm}[A scalar source observed through its integral]\label{th:cts}
Let $x(t)=b+\int_0^t u(s)\dd s$ on $[-h,h]$, with arbitrary $b$ and
$K$-Lipschitz $u$. Suppose all values of $x$ on this interval are
observed with uniform error at most $\sigma=Kh^2/2$, where $h>0$.
The exact minimax error for $u(0)$ is $Kh=\sqrt{2K\sigma}$.
The same radius holds if the source is required to be periodic with
period $4h$, even with the whole trajectory observed.
\end{thm}
\begin{proof}
Estimate $u(0)$ by $(y(h)-y(-h))/(2h)$. Each half integral deviates
from $hu(0)$ by at most $\int_0^h Ks\dd s=Kh^2/2$. The unknown start
cancels. Including noise gives $\sigma/h+Kh/2=Kh$.
For the reverse inequality choose $b=0$ and
$u_\pm(t)=\pm K(h-|t|)$ on $[-h,h]$. Both primitives have modulus
at most $\sigma$, so the identically zero record is admissible in
both experiments. The target values are $\pm Kh$.

For the whole-line claim use the explicit functions
\[
 u_\pm(t)=\pm K\big(h-\dist(t,4h\Z)\big).
\]
Distance to a set is $1$-Lipschitz. These sources have period $4h$,
and a shift by $2h$ reverses their signs. On $[0,2h]$ the primitive
of the positive choice is $K(ht-t^2/2)$. It is zero at both ends
and has maximum $Kh^2/2$. The integral over the first half-period
vanishes, so the same shift reverses the sign of the primitive as well.
Both trajectories consequently fit the zero record on the whole
line. Any rule applied to that record must incur error at least $Kh$
for one of the two opposite values at zero.
\end{proof}
For $K,\sigma>0$ the choice $h=\sqrt{2\sigma/K}$ balances noise and
bias. The statement prescribes a window of that size. It makes no
claim of optimality for a shorter prescribed interval. In a one-sided
experiment the same estimate applies at any point at least $h$ from
the initial time. A persistent ambiguity remains even when arbitrarily
many periods are recorded.

\subsection{A common criterion for mixtures}\label{separate}
The transfer test uses recurrence in time. A finite-record formulation
allows both impulses and continuous forcing, including in the presence of
unknown linear backgrounds.

Write the signed data in a Hilbert space $\mathcal Y$ as $y=Fw+Dz+e$. The target $w$ is a source and $z$ collects the initial state and other unrestricted linear nuisance parameters. For a fixed sensor $C$ the source part at the sample time is
\[
 (Fw)_n=\sum_{k<n}CA^{n-1-k}Bw_k,\qquad
 (Fw)(t)=\int_{(0,t]} CT(t-s)B\dd w(s).
\]
In the second formula a measure $w$ allows both a density and discrete atoms. Work with inputs and observations for which these operators are defined. Take the orthogonal projection $Q$ onto $\overline{\ran D}^{\,\perp}$. For any admissible source class $\mathcal W$ with at least two elements put
\[
 \kappa=\inf_{w\ne v\in\mathcal W}
    \frac{\norm{Q(Fw-Fv)}}{\norm{w-v}} .
\]
A Lipschitz decoder on the attainable data exists exactly when $\kappa>0$, and the best Lipschitz constant is $1/\kappa$. Indeed minimizing the measurement distance over differences in nuisance variables gives precisely the projected distance. If a decoder exists, take this infimum in its Lipschitz bound. Conversely, the lower bound defines a single-valued inverse on the image, with that constant. For a Hilbert source space and a bounded linear $F$ on the entire space, $(QF)^\dagger Q$ extends recovery to all data, with error at most $\norm e/\kappa$. For a finite mixture on a known dictionary with at most $r$ nonzero entries, $\kappa$ is the least singular value minimized over column restrictions of $QF$ of size at most $2r$, since any such vector is a difference of two $r$-sparse vectors.

\begin{thm}[Optimal linear recovery on the full data space]\label{th:bounded}
Let $A:E\to\mathcal Y$ and $P:E\to V$ be linear, where $\mathcal Y$
is Hilbert, $V$ is Banach and $E$ is a normed parameter space. For any
$K\ge0$ the following statements are equivalent.
\begin{enumerate}
\item Some function $F$ satisfies
$\norm{F(y)-Px}\le K\norm{y-Ax}$ for every $x,y$.
\item $\norm{Px}\le K\norm{Ax}$ for every $x$.
\item A bounded linear $R:\mathcal Y\to V$ satisfies $RA=P$ and
$\norm R\le K$.
\end{enumerate}
\end{thm}
\begin{proof}
In the first assertion set $x=y=0$ to get $F(0)=0$. Set $y=0$ again
to get the second assertion. That estimate makes $Ax\mapsto Px$
well defined and bounded. Extend to the closure by completeness, then
compose with orthogonal projection onto that closure. This proves the
third assertion without assuming closed range. Finally take $F=R$.
\end{proof}
For either time regime above use $A(w,z)=Fw+Dz$ and $P(w,z)=w$.
The same argument treats recovery of only selected linear features
of $w$. In particular a nonlinear rule cannot improve the uniform
constant here, even if one permits unbounded linear forward maps on
their specified domains. Sensor gains and the norm on the data are held
fixed in this comparison.

\begin{prop}[A deterministic error interval]\label{prop:radius}

For a constrained model put all parameters in $x\in X$, let $M(x)$ be the actual observation and $P(x)$ the target in any metric space, possibly modulo phase. For normed data define
\[
 \Omega(u)=\sup_{\norm{M(x)-M(x')}\le u}d(P(x),P(x')).
\]

The smallest worst-case reconstruction error with noise radius $\eps$ lies between $\Omega(2\eps)/2$ and $\Omega(2\eps)$.
\end{prop}
\begin{proof}
A midpoint observation can arise from either member of each such pair, giving the lower bound by the triangle inequality. Choosing any consistent model gives the upper bound. In particular stability in the Lipschitz sense on the image is exactly a uniform bound $\Omega(u)\le Ku$. This form retains restrictions such as the local background constraint in (6) and applies even when simple projection would remove the entire signal.
\end{proof}
Here the error is the infimum over arbitrary decision rules, and infinite
suprema are allowed. The midpoint argument uses a normed observation space.
It does not require linearity of the forward map.

\begin{cor}[Exact loss for real coordinates]\label{cor:coords}
Allow any forward model $M$, including a prescribed nonlinear class of
admissible forces, and real target coordinates $P_i$. Use supremum
loss over $i$, permitting arbitrary real coordinate estimates. There
is a rule with error at most $R$ for all data errors of norm at most
$\delta$ if and only if
\[
 \norm{M(x)-M(z)}\le2\delta
 \quad\Longrightarrow\quad
 |P_i(x)-P_i(z)|\le2R\quad\text{for all }i.
\]
Thus the optimal radius is exactly $\Omega(2\delta)/2$.
\end{cor}
\begin{proof}
A common midpoint gives necessity. For each record with a nonempty
feasible set, output the supremum of the feasible $i$th coordinates
minus $R$ in coordinate $i$. Every such set of values is bounded and
has diameter at most $2R$. Infeasible records can be assigned zero.
\end{proof}
This criterion tests the actual class of inputs, backgrounds, noise
and sample times. In particular it remains valid for mixtures of
periodic and aperiodic components without assuming they can be
separated. A collision with unequal targets fails the test already at
zero error.

\section{Impulses and a varying background}\label{burst}
\begin{problem}[Burst detection]
How much local variation and how little time separation can a predictive
sampler tolerate? Can local predictions be combined with moments to
recover a time within one sampling interval?
\end{problem}

A sudden change in an observation can have two quite different
explanations. The state already present may evolve rapidly, or a
new source may have acted. The point of predicting the next reading
from the preceding one is to cancel the contribution of the former.
What remains of the latter after this cancellation is the subject
of the estimates below.

We follow the mild-solution framework of Aldroubi, Huang, Kornelson
and Krishtal \cite{Predict}. The signal consists of an unknown initial
state, a locally integrable background $\eta$ and locally finitely many
impulses $f_j$ at positive times $\tau_j$. Write $T(t)$ for the known
strongly continuous semigroup, $\beta>0$ for the grid spacing, and
$m_i(g)$ for a noisy reading of $\langle x(i\beta),g\rangle$.

Use paired sensors $g,T(\beta)^*g$ and point measurements with errors of size $\le\sigma$. Take the state just after an impulse. The corresponding bin is $I_i=(i\beta,(i+1)\beta]$, so a boundary impulse is counted once. Assume no impulse at zero, where it could be absorbed into the initial state. The residual for $g$ is
\[
 \begin{aligned}
 y_i&=m_{i+1}(g)-m_i(T(\beta)^*g)=u_i+b_i+e_i,\qquad |e_i|\le2\sigma,\\
 u_i&=\sum_{\tau_j\in I_i}\langle T((i+1)\beta-\tau_j)f_j,g\rangle,\\
 b_i&=\int_0^\beta\langle T(\beta-s)\eta(i\beta+s),g\rangle\dd s .
 \end{aligned}
\]
This follows by splitting the mild solution at $i\beta$. In particular the initial state cancels.

\begin{thm}[Diameter of feasible impulses]\label{th:burst}

Consider $L$ consecutive bins. Suppose at most $r$ bins are occupied, $2r<L$, and $|b_i-b_j|\le D_g$ throughout the block. Every two decompositions consistent with the observations and these bounds satisfy
\[
                 \boxed{\quad|u_i-u'_i|\le2D_g+8\sigma\quad} \tag{6}
\]
in every bin.
\end{thm}
\begin{proof}
The union of both supports has cardinality $\le2r<L$. At a common empty bin the backgrounds differ by at most $4\sigma$. At any bin they differ by at most $2D_g+4\sigma$. Subtract the measurement equations to get (6).
\end{proof}

\begin{cor}[Sharp scalar radius]\label{cor:radius}
Consider real residuals $y_i=b_i+u_i+e_i$ on a fixed block, with independent
constraints $|e_i|\le e$, $\max_{i,j}|b_i-b_j|\le D$ and at most $r$
nonzero impulses. If $1\le r<L/2$, the minimax error for the impulse
vector in the supremum norm is exactly $D+2e$.
\end{cor}
\begin{proof}
For the upper bound put $\sigma=e/2$ in the preceding diameter estimate.
For each coordinate take the supremum of its feasible values and subtract
$D+2e$. This single vector of estimates has the required error, even when
it does not itself satisfy the sparsity constraint. For the lower bound
fix a bin $j$ and consider zero data. Take $b_i=e$ off $j$ and
$b_j=D+e$, $u_j=-(D+2e)$ with $u_i=0$ elsewhere. The required residual
errors have modulus $e$. Negating both $b$ and $u$ gives the same record
and the opposite target. The two targets lie a distance $2(D+2e)$ apart.
\end{proof}
The independence condition concerns residual errors. Paired noisy point
samples can induce correlations, so only the upper estimate is asserted
for the general point-sampling experiment.

\sub{A decoder and conversion to amplitudes}
For finitely many sensors one can enumerate supports of size $\le r$ and solve the displayed convex feasibility inequalities on each support. Any feasible choice works. Alternatively estimate $b_i$ by the block median of real and imaginary parts separately. A strict majority are clean, so each median is within $D_g+2\sigma$ of its corresponding true component at bin $i$. Subtracting it gives error $\le\sqrt2(D_g+2\sigma)+2\sigma$.

For the feasible decoder put $E=\sup_g(2D_g+8\sigma)$. Declare a bin active if its estimated row has supremum norm $>E$. There are no false positives and every row of norm $>2E$ is detected. If at most one burst occurs there, its time has midpoint error $\le\beta/2$. Write $C_0 f=(\langle f,g\rangle)_g$ and assume the inverse on its amplitude range is $S$-Lipschitz. Let $d_\beta=\sup_{0\le t\le\beta,g}\norm{(T(t)^*-I)g}$. Fit the estimated row by a point in the amplitude range to within $\tau>0$ of the best residual. Then
\[
           \norm{\widehat f-f}\le S\,[2(E+d_\beta\norm f)+\tau].
\]
The true amplitude has residual at most $E+d_\beta\norm f$. The triangle inequality proves the bound without assuming the inverse is defined off its range. Strong continuity alone need not give $d_\beta\to0$ for an infinite family.

\subsection{A threshold for point data}\label{spacing}
\begin{thm}\label{th:gap}
Suppose a positive minimum gap $\gamma$ is prescribed. When $\gamma>2\beta$,
a finite block length depending only on the ratio $\gamma/\beta$ suffices
for (6) on every block with the stated oscillation bound. If $\gamma\le2\beta$,
no uniform finite bound on signed bin amplitudes in terms of the grid
spacing and a positive Lipschitz constant alone holds even for scalar
identity dynamics and exact data. Here the number of impulses may be
arbitrarily large but finite.
\end{thm}
\begin{proof}
Suppose consecutive impulses are separated by at least $\gamma>2\beta$. Choose $L$ large enough that $2(1+L\beta/\gamma)<L$. Every block of $L$ bins contains at most $1+L\beta/\gamma$ impulses. Thus (6) applies.

Even with $T(t)=I$, one scalar sensor and zero noise, no uniform amplitude error bound depending only on $\beta$ and a fixed positive Lipschitz constant survives at separation $2\beta$. For any requested discrepancy $R>0$ use the background
\[
 h(t)=\max\{0,R/\beta+K\beta-Kt\},\qquad t\ge0,\quad K>0 .
\]
It is $K$-Lipschitz and eventually zero. Put $a_i=\int_{I_i}h(s)\dd s$.
In particular $a_0\ge R$. Compare
\begin{itemize}
\item zero background with a positive impulse $a_i$ in each even bin having $a_i>0$,
\item background $h$ with a negative impulse $-a_i$ in each odd bin having $a_i>0$.
\end{itemize}
Both increments equal $a_i$ on even bins and zero on odd bins. Equal initial states give identical data at every grid time. Use midpoints for spacing $2\beta$. For any finite example the offsets within bins can even increase slightly with the bin index to make gaps strictly larger than $2\beta$, without a prescribed positive margin. There is no common bound on the background level at zero in this
model. Even with $h(0)=0$, a compactly supported triangular pulse of
slope bound $K$ and arbitrary height, placed far enough out, gives the
same construction with a large difference near the peak. This proves sharpness for a fixed gap guarantee in the class of signed bursts with unbounded train length and unknown Lipschitz background. 
\end{proof}

For the positive direction one may take
$L=\lfloor 2\gamma/(\gamma-2\beta)\rfloor+1$ and
$r=\lfloor1+L\beta/\gamma\rfloor$. Thus a smaller safety margin requires
a longer observation block. The preceding ambiguity concerns signed
sources and the stated grid. Additional measurements inside a bin are a
different experiment.

\sub{What regularity is actually used}
Put $M_\beta=\sup_{0\le s\le\beta}\norm{T(s)}$. A valid oscillation bound is
\[
 D_g=M_\beta\norm g\max_{i,j\text{ in block}}
 \int_0^\beta \norm{\eta(i\beta+s)-\eta(j\beta+s)}\dd s .
\]
This permits locally integrable backgrounds. A modulus $\omega$ gives $D_g\le M_\beta\norm g\,\beta\omega((L-1)\beta)$, including H\"older and Lipschitz cases. For fixed $\beta,L$ it suffices at late times that $\int_t^{t+\beta}\norm{\eta(s+\beta)-\eta(s)}\dd s\to0$. Telescoping then gives $D_g\to0$ for each fixed sensor, uniformly for bounded sensor families. This conclusion concerns the tail. With no early bounds, even scalar identity dynamics allow an early impulse to be mimicked on the grid by a background supported in its bin.

\sub{Suppressing a locally smooth background}
Assume here that $\eta$ is $k$ times continuously differentiable. Let $\Delta b_i=b_{i+1}-b_i$. For the predictive residual in \refpage{burst}, repeated differencing gives
\[
 |\Delta^k b_i|\le M_\beta\norm g\,\beta^{k+1}
 \sup_{[i\beta,(i+k+1)\beta]}\norm{\eta^{(k)}},\qquad
 |\Delta^k e_i|\le 2^{k+1}\sigma .
\]
For the first estimate, write each forward difference of $\eta$ as an integral of its derivative over an interval of length $\beta$ and iterate $k$ times. The second is the sum of absolute binomial coefficients. If only bin $i$ is active among $i,\ldots,i+k$, then $(-1)^k\Delta^k y_i$ estimates $u_i$ with error bounded by their sum. Polynomials of degree below $k$ disappear exactly. Increasing $k$ improves the smooth-background term but increases the worst-case noise factor.

For completeness, the local difference estimate itself follows
without iterated integrals. For a Banach-valued $f$ with derivatives
through order $k$ on $[a,a+k\beta]$, put
$\Delta_\beta f(t)=f(t+\beta)-f(t)$. Then
\[
 \norm{\Delta_\beta^k f(a)}\le
 \beta^k\sup_{[a,a+k\beta]}\norm{f^{(k)}} .
\]
Indeed $\Delta_\beta f$ has derivatives through order $k-1$ on
$[a,a+(k-1)\beta]$, and the norm of its last derivative is at most
$\beta\sup\norm{f^{(k)}}$ by the mean value inequality. Induct from
$k=0$. Apply this estimate to each translated forcing before integrating
over the bin. Only the indicated local derivative bound enters.

\subsection{Predictive screening and localized moments}

First use the guaranteed screen in \refpage{burst}. In each retained bin take the following localized averages. For each $g\in D(G^*)$, with semigroup generator $G$, let $l=i\beta$, $r=l+\beta$, $\omega_k=2\pi k/\beta$ and $z(t)=\langle x(t),g\rangle$. Integration of the weak state equation against an exponential gives the measurable moment
\[
 \begin{aligned}
 m_k &=z(r)-z(l)+\int_l^r e^{-i\omega_k(t-l)}
 \big[i\omega_k z(t)-\langle x(t),G^*g\rangle\big]\dd t\\
 &=\sum_{\tau_j\in(l,r]}\langle f_j,g\rangle\,\zeta_j^k
       +\int_l^r e^{-i\omega_k(t-l)}\langle\eta(t),g\rangle\dd t,\qquad
 \zeta_j=e^{-2\pi i(\tau_j-l)/\beta}.
 \end{aligned}
\]
\sub{What the weak measurements require}\label{weakdata}
We first pass from vector trajectories to scalar data. Write $g,q$ for
the bounded complex linear sensor functionals on the state space.
In the Hilbert case we use the same letter for $g$ and its representing
vector, so $g(x)=\langle x,g\rangle$ and $q(x)=\langle x,G^*g\rangle$. The only derivative assumption is
\[
       \left.\frac{\mathrm d}{\mathrm dh}\right|_{h=0+} g(T(h)x)
          =q(x)\qquad\text{for every }x.
\]
For a sensor in the domain of the adjoint generator this follows by
pairing the adjoint difference quotient with $x$. The semigroup law
then gives the right derivative at every positive time. It is continuous
by strong continuity, so
\[
 \int_u^t q(T(v-u)x)\dd v=g(T(t-u)x)-g(x),\qquad u\le t.
\]
Apply this first to the initial state at $l$, then to each jump starting
at its own time. For the Bochner integrable input $\eta$, let
$R(v)=\int_l^v T(v-u)\eta(u)\dd u$. Local boundedness of $T$ bounds
the integrand on the triangle by $M\norm{\eta(u)}$. Joint continuity
of the action gives strong measurability. Fubini gives
\[
 \int_l^t q(R(v))\dd v
 =\int_l^t \big[g(T(t-u)\eta(u))-g(\eta(u))\big]\dd u
 =g(R(t))-\int_l^t g(\eta(u))\dd u.
\]
Thus no derivative of the trajectory at a jump is needed. Write
\[
 \begin{aligned}
 z(t)&=b(t)+\sum_j a_j{\bf1}_{[\tau_j,r]}(t),\qquad
 b(t)=b(l)+\int_l^t(f+e)(u)\dd u,\\
 f(t)&=\langle x(t),G^*g\rangle,\qquad e(t)=\langle\eta(t),g\rangle,
 \qquad a_j=\langle f_j,g\rangle .
 \end{aligned}
\]
Here $f$ is the measured generator term and $e$ the unmeasured
background. For a $C^1$ test function $\phi$, the quantity
\[
  \phi(r)z(r)-\phi(l)z(l)-
    \int_l^r\big(\phi'(t)z(t)+\phi(t)f(t)\big)\dd t
\]
equals $\sum_j\phi(\tau_j)a_j+\int_l^r\phi e$.
Indeed Fubini on $l<u\le t\le r$ gives
\[
 \int_l^r \phi'(t)\int_l^t(f+e)(u)\dd u\dd t
 =\int_l^r\big(\phi(r)-\phi(u)\big)(f+e)(u)\dd u .
\]
Each step contributes $(\phi(r)-\phi(\tau_j))a_j$ to the derivative
integral. A jump at $r$ contributes zero there and contributes its
full value to the endpoint term. These calculations give the formula.

For $\phi(t)=e^{-i\omega_k(t-l)}$ the two endpoint values are one.
For $k>0$ the integral of $\phi$ vanishes by integrating
$\phi'=-i\omega_k\phi$. The map $t\mapsto e^{-2\pi i(t-l)/\beta}$
is one-to-one on $(l,r]$ because two equal phases differ by an
integer number of periods and the time difference is strictly less
than one period in modulus. Compare two candidate records with
possibly different unknown constant backgrounds, each with at most
$s$ distinct visible jumps. On the union of their time sets, pad
missing coefficients by zero. The first $2s$ positive harmonics give
a homogeneous Vandermonde system for the coefficient differences
multiplied by their nonzero nodes. The isolation proof below forces
each difference to vanish. This argument also specifies which
ambiguity remains if several physical events have the same time.
Only the sum of their amplitudes is observed by this sensor.

A background with modulus $\omega$ contributes at most $\beta\norm g\omega(\beta)$ by subtracting its value at $l$. Include endpoint and quadrature errors in a total moment error $\eps$.

For a single visible amplitude $a$, $m_1=a\zeta+e_1$, $m_2=a\zeta^2+e_2$ with $|e_i|\le\eps$. If $|a|>\eps$,
\[
 |m_2/m_1-\zeta|\le 2\eps/(|a|-\eps).
\]

Indeed $|m_2-\zeta m_1|\le2\eps$ and $|m_1|\ge |a|-\eps$.

Project the ratio to a nearest unit point $\widehat\zeta$ and estimate $a$ by $m_1/\widehat\zeta$. For a nonzero ratio divide it by its modulus, and at zero choose $1$. The chord error is at most twice this bound and the amplitude error is $\le\eps+|a|\,|\widehat\zeta-\zeta|$. Circular time error is $\le\beta|\widehat\zeta-\zeta|/4$. The time estimate follows from $2\sin(\pi u/\beta)\ge4u/\beta$ for $0\le u\le\beta/2$. Here the signed displacement can be taken as $-\beta\arg(\widehat\zeta/\zeta)/(2\pi)$. Proposition~\ref{prop:posterior} below tests the endpoint margin using only the data and error budget. With $s$ distinct visible nodes and exact moments $1,\ldots,2s$, the Hankel matrix factors as $V\operatorname{diag}(a_j\zeta_j)V^T$ with invertible Vandermonde $V$. Solve the monic recurrence and then the amplitudes. Screening a multi-burst bin can fail by cancellation. Use moments in every bin if that is a possibility.

\sub{How close must a competing node be?}\label{isolation}
Prony methods in dynamical sampling also arise in identification and
phase retrieval \cite{Tang,BH}. The following elementary estimate
relates a small moment residual directly to node locations. It does
not require preliminary inversion of a Hankel matrix.
\begin{prop}[Isolation by differences]\label{prop:isolation}
Suppose $z,w_j,a,b_j\in\C$ and
\[
 \left|a z^n+\sum_{j\in S} b_jw_j^n\right|\le\varepsilon
                   \qquad(0\le n\le |S|).
\]
Then
\[
 \boxed{\quad |a|\prod_{j\in S}|z-w_j|
           \le\varepsilon\prod_{j\in S}(1+|w_j|).\quad}
\]
\end{prop}
\begin{proof}
Write $E$ for the forward shift. Applying $E-w_j$ removes one
summand, multiplies the distinguished coefficient by $z-w_j$, and
increases the residual bound by a factor at most $1+|w_j|$. It consumes
one sample. Iterate, then evaluate at zero.
\end{proof}
For example compare $s$ distinct unit nodes $z_i$ with a fit of $s$
unit nodes $w_j$. Assume the records differ by at most $\varepsilon$
at the first $2s$ moments. Suppose $|a_i|\ge a_*>0$ and the true nodes
have pairwise chord distances at least $\Delta>0$. Isolating $z_i$
against the other $2s-1$ terms gives
\[
 \min_j |z_i-w_j|\le
 \left(\frac{2^{2s-1}\varepsilon}{a_*\Delta^{s-1}}\right)^{1/s}.
\]
Moments starting at one simply multiply each coefficient by its unit
node. A bound smaller than $\Delta/2$ forces a unique matching by
disjointness of the balls and the count of fitted nodes. If the fit
and the true moments each lie within $e$ of the data, use
$\varepsilon=2e$. At zero residual, first combine repeated nodes and
apply the proposition to the union of the two supports. Every
coefficient difference vanishes. This proves exact simple-node
uniqueness without a rank assumption on the measured Hankel matrix.

\subsection{Exponentially decaying bursts}
Decaying inputs and catalyst models have their own recovery algorithms
\cite{Decay,Catalyst}. The following observation connects them with the
recurrence argument in \S\ref{jordan}. It requires smooth weighted
averages, which cannot in general be inferred from two endpoint values.

\begin{prop}[A finite set of known decay rates]\label{prop:tails}
In a bin $(l,l+\beta)$ let the scalar forcing seen by $g$ be a polynomial
of degree $<m$, a sum of old exponential tails and at most $s$ new bursts
of the form
\[
 \sum_{\nu=1}^d a_{j\nu}{\bf1}_{t\ge\tau_j}
            e^{-\alpha_\nu(t-\tau_j)} .
\]
All rates $\alpha_\nu>0$ are distinct and known, and all tails have
rates in this list. The new times are distinct and lie in a known closed
subinterval of the open bin. A collection of $2sd$ exact scalar weak
measurements determines the new times and all their coefficients,
omitting bursts with zero coefficient vector for this sensor.
\end{prop}
\begin{proof}
Put $r=l+\beta$, $\partial=\mathrm d/\mathrm dt$,
$Q(z)=\prod_\nu(z+\alpha_\nu)$ and
$Q_\nu(z)=\prod_{\ell\ne\nu}(z+\alpha_\ell)$. Choose
$0<\delta\le\beta/2$ such that all onsets belong to
$[l+\delta,r-\delta]$. A smooth cutoff $\chi$ centred at the
midpoint can be chosen equal to one up to radius $\beta/2-\delta/2$
and zero from radius $\beta/2-\delta/4$ onwards. These radii are
fixed independently of the unknown times. With $w_k=2\pi i k/\beta$
use
\[
 \psi_k(t)=\chi(t)e^{-w_k(t-l)},\qquad
 \phi_k=Q(-\partial)(-\partial)^m\psi_k,\qquad 1\le k\le 2sd.
\]
All derivatives of $\psi_k$ vanish at both endpoints. Write $z$
for the observed state coordinate and $f$ for its measured generator
term as in \S\ref{weakdata}. If $b$ denotes the scalar forcing,
the required data are the $2sd$ scalar values
\[
 M_k=-\int_l^r \big(\phi'_k(t)z(t)+\phi_k(t)f(t)\big)\dd t
     =\int_l^r\phi_k(t)b(t)\dd t .
\]
The equality uses only the integrated equation for $z$ and the
vanishing endpoints. It does not differentiate the observations.

To see what survives, commute the constant-coefficient factors and
integrate $(-\partial)^m$ by parts onto the background polynomial.
Its contribution vanishes. For a single rate the key identity is
\[
 \int_\tau^r \big(\alpha v(t)-v'(t)\big)e^{-\alpha(t-\tau)}\dd t
      =v(\tau)\qquad(v(r)=0).
\]
It follows by differentiating $-v(t)e^{-\alpha(t-\tau)}$. For rate
$\alpha_\nu$ take $v=Q_\nu(-\partial)(-\partial)^m\psi_k$.
An old tail starts at $l$ with its current amplitude, so its
contribution is $v(l)=0$. At a new time the cutoff is locally
constant and $v(\tau_j)=w_k^m Q_\nu(w_k)e^{-w_k(\tau_j-l)}$.
An onset value at a single point has no effect on the integral.
Thus, with $\zeta_j=e^{-2\pi i(\tau_j-l)/\beta}$, we obtain
\[
 c_k=M_k/w_k^m=\sum_j\zeta_j^k p_j(k),\qquad
 p_j(k)=\sum_\nu a_{j\nu}Q_\nu(w_k).
\]
The polynomial $p_j$ has degree at most $d-1$. The shift $E$ on sequences
satisfies $(E-\zeta)(\zeta^k p(k))=\zeta^{k+1}\Delta p(k)$. Thus the
minimal polynomial of this term is $(z-\zeta)^{1+\deg p}$ for $p\ne0$.
On other nodes the same factor acts invertibly, since the diagonal
coefficient on polynomials is the nonzero difference of the nodes.
Coprimality gives the product of these factors, of degree at most $sd$.
The finite test of Proposition~\ref{prop:rec} recovers it. The nodes fix
the times uniquely in the open bin. The coefficients of the polynomials
are determined by the first as many equations as the recurrence degree.
Indeed a null vector there gives a zero sequence by the recurrence,
and isolating each node by the other factors forces every polynomial
to vanish. Finally the $Q_\nu$ form a basis by evaluation at
$-\alpha_\nu$, so the $a_{j\nu}$ are determined.
\end{proof}
\sub{Uniqueness directly from the reduced moments}\label{sec:jets}
There is a useful second proof of the algebraic step. Compare two
representations on the union $S$ of their nodes, filling missing rows
with zeros. Put $\xi=2\pi i/\beta$ and $n=k-1$. The difference sequence
is $\sum_{j\in S} f_j(n)$, where
\[
 f_j(n)=\zeta_j^n P_j(n),\qquad
 P_j(n)=\zeta_j\sum_\nu(a_{j\nu}-a'_{j\nu})
               \prod_{\ell\ne\nu}(\xi(n+1)+\alpha_\ell).
\]
It vanishes for at least $d|S|$ consecutive indices starting at zero.
Write $D_z=E-zI$. The operators $D_z$ commute and $D_{\zeta_j}^df_j=0$
by the polynomial difference identity. Removing one node $z$ by
applying $D_z^d$ costs $d$ samples. On $\ker D_w^d$ for $w\ne z$ this
operation is injective, since $D_z=(w-z)I+D_w$ there. Induction on
$|S|$ forces each of the other terms to vanish. The remaining term
has its first $d$ values zero and obeys a monic order-$d$ recurrence,
so it too vanishes. Each $\zeta_j$ is nonzero, hence $P_j$ is a
polynomial with infinitely many zeros. Evaluate it at
$n=-1-\alpha_\nu/\xi$ to isolate
\[
 \zeta_j(a_{j\nu}-a'_{j\nu})\prod_{\ell\ne\nu}(\alpha_\ell-\alpha_\nu)=0.
\]
Distinctness of the rates gives equality of every coefficient.
This proves identifiability even when the top coefficient of a
particular polynomial cancels.

No uniform conditioning is claimed as the nodes merge. Derivatives of the
cutoff may also be large when the onset margin is small.

\sub{A time interval computed from the measurements}\label{sec:actual}
A circular time estimate near the boundary of a bin can correspond to
two very different physical times. We give a test for when this ambiguity
is absent. In particular the test can be applied before the true amplitude
is known.

\begin{prop}[One jump with noisy records]\label{prop:posterior}
Suppose a single jump occurs at $\tau\in(l,r]$, with visible amplitude
$a$. Let $\beta=r-l$. In the notation of \S\ref{weakdata}, suppose
$|e-c|\le\rho$ on the bin for some complex constant $c$. Let $Z,F$ be
integrable records satisfying $|Z-z|\le\delta$ on $[l,r]$ and
$|F-f|\le\gamma$ on $(l,r]$. Form the first two harmonic measurements
from $Z,F$, each with additional error at most $\kappa$, and call the
results $p,s$. Take
\[
 \eps\ \ge\
 \kappa+2\delta+\beta\bigl(\max_{k=1,2}|\omega_k|\delta+\gamma+\rho\bigr).
\]
For $p\ne0$, project $s/p$ to the nearest unit point $w$, choosing $1$
at zero. Let $\widehat t\in(l,r]$ be the unique representative with
$\zeta(\widehat t)=w$, set $\widehat a=p/w$, and put
$D=\beta\eps/|p|$. Then
\[
 |a|\ge |p|-\eps,\qquad |\widehat a-a|\le5\eps,\qquad
 |w-\zeta(\tau)|\le4\eps/|p|.
\]
Moreover,
\[
 \boxed{\quad l+D<\widehat t,\quad \widehat t+D\le r
       \quad\Longrightarrow\quad |\widehat t-\tau|\le D.\quad}
\]
\end{prop}
\begin{proof}
Put $z_0=\zeta(\tau)$. The two endpoint errors sum in modulus to at
most $2\delta$. The integrand error at harmonic $k$ is bounded by
$|\omega_k|\delta+\gamma$ because the exponential has modulus one.
The constant $c$ integrates to zero at that harmonic. Consequently
$|p-az_0|,|s-az_0^2|\le\eps$. This gives the lower estimate on $|a|$.
Now $|s-z_0p|\le2\eps$ and projection increases the distance to $z_0$
by a factor of at most two. This proves the chord bound. To avoid
introducing $|a|$ into the amplitude estimate, use
\[
   (\widehat a-a)z_0=\widehat a(z_0-w)+(p-az_0).
\]
Since $|\widehat a|=|p|$, the two terms cost at most $4\eps$ and
$\eps$. Finally take $v=-\beta\arg(w)/(2\pi)$. The representative is
$l+v$ if $v>0$ and $r+v$ otherwise. The chord estimate gives a
displacement of modulus at most $D$ from $\widehat t$ to a time with
phase $z_0$. Under the two displayed inequalities this time belongs
to $(l,r]$, where the phase is injective. It must be $\tau$.
\end{proof}
When $|p|>\eps$ the same observations also exclude a bin with no
visible jump under this model. If the interval crosses an endpoint,
one can still report the circular estimate. 
\begin{cor}[A finite sampling rule]\label{cor:mesh}
For $k=1,2$ write $\phi_k(t)=e^{-i\omega_k(t-l)}$ and let
$W_k=\phi_k' Z+\phi_k F$. On a mesh $l=u_0<\cdots<u_n=r$ of
maximum step $h$, use the readings
\[
   m_k=Z(r)-Z(l)-\sum_{j=0}^{n-1}(u_{j+1}-u_j)W_k(u_{j+1}).
\]
Suppose each $W_k$ has total variation at most $L$ on $[l,r]$.
Then Proposition~\ref{prop:posterior} holds with $p=m_1$,
$s=m_2$ and $\kappa=Lh$.
\end{cor}
\begin{proof}
Fix $k$. Let $V(t)$ be the variation of $W_k$ on $[l,t]$.
On a cell $(u_j,u_{j+1}]$ the integrand differs from its value at
the right endpoint by at most $V(u_{j+1})-V(u_j)$.
The integral error on the cell is at most $h$ times this difference.
Summing gives $h(V(r)-V(l))\le hL$.
\end{proof}
A jump inside a cell is allowed. A uniform noise bound on its own
does not bound the variation of the measured integrand.

\section{Limiting profiles and phaseless targets}\label{nonlinear}
\begin{problem}[Nonlinear and phaseless data]
Can a nonlinear evolution encode a periodic or almost-periodic target in
its limiting trajectory? If only magnitudes are observed, can the forcing
still be determined when the initial state is unknown?
\end{problem}

The stationary theory in \cite{Stationary} extracts a limiting response.
We first isolate the precise role of realizability. We then treat the
loss of phase directly on the joint space of states and sources.

\sub{A realizable response map}
Let $P$ be a Banach space of source profiles. Let $D$ be a data space with bounded linear extraction $Q:D\to Y$ of an output profile and a bounded linear embedding $J:Y\to D$ of exact profiles. For instance use the residue limits in $M_N$ or the contractive projection in \refpage{common}. Write $d(h,p)$ for data generated from start or history $h$ and source profile $p$, allowing decaying input errors as part of $h$. Suppose
\[
 Qd(h,p)=Tp,\qquad T:P\to Y\ \text{bounded linear},\qquad
 \forall p\ \exists h\quad d(h,p)=JTp .
\]
The last assumption says that a trajectory on the limiting profile is allowed. For a constant profile this amounts to allowing the system to start at equilibrium.

\begin{prop}[Realizable profiles]\label{prop:nonlin}

A bounded linear decoder $R:D\to P$ satisfying $R\,d(h,p)=p$ for all $h,p$ exists exactly when $T$ has a bounded linear left inverse.
\end{prop}
\begin{proof}
$RJ$ must be one by exact realization. Conversely, for a left inverse $L$ take $R=LQ$. Its perturbation bound is $\norm{R(d+e)-p}\le\norm L\norm Q\norm e$. Equivalently $T$ is bounded below and its range is complemented in $Y$, since $TL$ is a bounded projection and the inverse on a closed range can be composed with such a projection.
\end{proof}

For period $N$, the profile spaces can be Hilbert products. If $S:P\to H^N$ is the limiting state response, $T=(I_N\otimes C)S$. Its lower bound is precisely the frame condition for $\{S^*(e_j\otimes g_k)\}_{0\le j<N,k}$ when $C$ is analysis by $(g_k)$. This does not require the limiting response to be diagonal in frequency. For a general Banach profile space, a lower bound suffices for an inverse on the range. Complementation matters for a linear decoder on all data.

\sub{A checkable nonlinear family}
Let $X(p)_n$ be a bounded linear assignment of the desired state profile and suppose
\[
 x_{n+1}=X(p)_{n+1}+F_n(x_n-X(p)_n)+r_n,\qquad
 F_n(0)=0,\quad\norm{F_n(v)}\le\rho\norm v,\quad 0\le\rho<1 .
\]
For $r_n\to0$, the error tends to zero by the geometric recurrence. The choice $x_0=X(p)_0$, $r=0$ gives exact realization. More generally, for a nonlinear map of profiles $T$, existence of a Lipschitz inverse \emph{on the observed profile set} is equivalent to $\norm{Tp-Tq}\ge c\norm{p-q}$ for all $p,q$ and some $c>0$, by applying the inverse in one direction and defining it on the image in the other.

\subsection{A nonlinear recurrence with an unknown additive input}
There is a more concrete extension in which even the map of limiting
profiles can be nonlinear. Write $\mathcal P(V)$ for either the
$N$-periodic $V$-valued sequences or all Bohr almost-periodic sequences
on $\Z$ with the uniform norm. Take the same choice throughout.
\begin{thm}[Inversion by a contraction]\label{th:nonlinear}
Consider
\[
 x_{n+1}=F(x_n)+B(p_n+r_n),\qquad y_n=Cx_n,
 \quad p\in\mathcal P(W),\quad r_n\longrightarrow0 .
\]
Assume $F:H\to H$ is Lipschitz with constant $0\le\rho<1$ and $B,C$
are bounded linear operators as in \S\ref{period}.
There is a unique state profile $X(p)\in\mathcal P(H)$ attracting every
trajectory. Suppose $L:Y\to W$ is bounded linear, $LCB=I_W$, and
\[
                q=\frac{\norm L\norm C\,\rho\norm B}{1-\rho}<1 .
\]
Then a decoder on output profiles recovers $p$ by iteration, with
Lipschitz constant at most $\norm L/(1-q)$. The same bound holds after
extracting the limiting output from the one-sided record.
\end{thm}
\begin{proof}
The map $Z\mapsto(F(Z_{n-1})+Bp_{n-1})_{n\in\Z}$ preserves the profile
space. In the almost-periodic case, the set of translates is relatively
compact in the uniform norm and composition with $F$ is Lipschitz in that
norm. The map contracts by $\rho$. Its fixed point satisfies
\[
 \norm{X(p)-X(p')}_\infty
 \le \frac{\norm B}{1-\rho}\norm{p-p'}_\infty .
\]
The error relative to this state satisfies
$e_{n+1}\le\rho e_n+\norm B\norm{r_n}$, so it tends to zero, as follows
by splitting the geometric convolution into recent and remote lags.
Extract the limiting output $d=CX(p)$ as in \S\ref{common}.
For a trial input $v$, form
\[
           (\Phi_d v)_n=L\big(d_{n+1}-CF(X(v)_n)\big).
\]
This map preserves $\mathcal P(W)$, contracts by $q$, and fixes $p$.
Iteration from any starting profile therefore converges to $p$.
For two data profiles the fixed points differ by at most
$\norm L\norm{d-d'}_\infty$ plus $q$ times their own distance. Rearranging
gives the claimed bound. The extraction map is contractive.
\end{proof}
There is a convenient way to handle the almost-periodic case without
first constructing a complete subspace of profiles. Carry out both
contractions on the entire Banach spaces of bounded two-sided sequences.
For the translation $\tau_i p(t)=p(t+i)$ the response and inverse
maps commute with $\tau_i$, by uniqueness of the respective fixed
points. If one of these maps $R$ has Lipschitz constant $K$, then
\[
  \norm{\tau_i Rp-\tau_j Rp}_\infty
      \le K\norm{\tau_i p-\tau_j p}_\infty .
\]
A finite coloring of translates at tolerance $\varepsilon/(1+K)$
therefore works at tolerance $\varepsilon$ for the output. This
proves preservation of almost-periodicity. Exact periods are preserved
by the same commutation relation. In particular the ambient-space
iteration is valid even if the initial guess has no recurrence.

For example, $B=C=L=I$ and $F(v)=\rho v/(1+\norm v)$ on a Hilbert space
give a nonlinear input response. The radial map $v\mapsto v/(1+\norm v)$
is nonexpansive. For $r=\norm v\ge s=\norm u$, splitting the difference
at $u/(1+r)$ gives a bound
$\norm{v-u}(1+s/(1+s))/(1+r)\le\norm{v-u}$.
The theorem applies when $\rho<1/2$. Full state observations also give
the direct inverse $p_n=X(p)_{n+1}-F(X(p)_n)$ for every $\rho<1$, so the
smallness test is sufficient and can be conservative.

\subsection{A causal observer for the source}\label{sec:observer}
The preceding iteration reconstructs a source from a limiting state
profile. One can sometimes reconstruct the input even when the state
itself grows without bound. The useful contraction is then the one
remaining after a measurement correction.

\begin{thm}[Recovery from an expanding evolution]\label{th:observer}
Let $x_{n+1}=F(x_n)+Bu_n$ and $\norm{y_{n+1}-Cx_{n+1}}\le\sigma$.
Suppose $LCB=I$, $F-BLCF$ is $\rho$-Lipschitz with $0\le\rho<1$,
and $LCF$ is $K$-Lipschitz. From any starting estimate $z_0$ define
\[
 \widehat u_n=L(y_{n+1}-CF(z_n)),\qquad
 z_{n+1}=F(z_n)+B\widehat u_n .
\]
Then
\[
 \norm{\widehat u_n-u_n}\le K\rho^n\norm{z_0-x_0}+E_\sigma,\qquad
 E_\sigma=\norm L\sigma\left(1+\frac{K\norm B}{1-\rho}\right).
\]
If $p$ is an almost-periodic profile on $\Z$ with
$\limsup_{n\to\infty}\norm{u_n-p_n}\le\delta$, there is a rule on the
one-sided data recovering the entire profile with uniform error at
most $2(\delta+E_\sigma)$. In particular with exact observations and a
vanishing transient the profile is recovered exactly for every start.
\end{thm}
\begin{proof}
Write $d_n=L(y_{n+1}-Cx_{n+1})$. The input error is
$LCF(x_n)-LCF(z_n)+d_n$. Substitution in the state recursion yields
\[
 \norm{z_{n+1}-x_{n+1}}\le
 \rho\norm{z_n-x_n}+\norm B\norm L\sigma .
\]
Sum the geometric bound and use the input error identity. For the
second conclusion start at $z_0=0$ and choose any almost-periodic
profile within limiting error $\delta+E_\sigma$ of $\widehat u$.
The true profile is feasible. Lemma~\ref{lem:return} bounds the distance
between any two choices. Set the answer to zero on infeasible data.
This last selection uses the full record. The input estimate itself
uses only measurements through time $n+1$.
\end{proof}
For instance take $H=\R^2$, $Bv=(v,0)$, $C(a,b)=a$, $L=I$ and
$F(a,b)=(2a+\sin b,b/2)$. Here $F-BLCF$ has Lipschitz constant
$1/2$, while the first state can grow exponentially even for zero
input. The observer applies with $K=\sqrt5$ by Cauchy--Schwarz.

\subsection{Real magnitudes and an unobserved initial state}\label{phase}
The classical complement property \cite{BCE} corresponds to taking the
whole unknown as target. For space--time measurements see \cite{Phase}.
For the full-target stability theory see \cite{BW,BZ}. An invisible nuisance variable need not destroy identifiability of
the source.

A linear state equation gives a linear map $M$ from a joint parameter $z=(x_0,w)$ to stacked signed or complex samples. For a finite discrete record its rows arise from
\[
 y_n=CA^n x_0+\sum_{k=0}^{n-1} CA^{n-1-k}Bw_k .
\]
The continuous counterpart uses $CT(t)x_0$ plus a convolution. Let $Pz=w$ be the target. This puts missing input information and missing phase in a single observation model. The target may be determined even if the initial state is ambiguous.

\begin{thm}[Complement property for a target]\label{th:phase}

Write $M_S$ for a restriction of the measurement rows. For unrestricted real linear parameter space, $|Mz|$ determines $Pz$ up to a common sign if and only if, for every row subset $S$,
\[
       \ker M_S\subset\ker P \qquad\text{or}\qquad
       \ker M_{S^c}\subset\ker P. \tag{7}
\]
\end{thm}

\begin{proof}
Indeed, for a collision, put the rows where the signed data agree in $S$. Then $z-z'\in\ker M_S$ and $z+z'\in\ker M_{S^c}$. Either inclusion gives the desired conclusion. If both fail, take $u,v$ in the respective kernels with $Pu,Pv\ne0$. Then $(v+u)/2$ and $(v-u)/2$ have identical magnitudes and targets unequal up to sign.
\end{proof}

\begin{thm}[Optimal real stability constant]\label{th:constant}
Let the index set $I$ be finite and let $P\ne0$ be a real linear target
in a normed space. For $S\subset I$ put
$a_S=\inf_{\norm{Pu}=1}\norm{M_Su}_2$. Put $c_*=\min_{S\subset I}(a_S^2+a_{S^c}^2)^{1/2}$.
Then $c_*$ is the largest $c\ge0$ for which
\[
  \norm{|Mx|-|My|}_2\ \ge\
  c\min\{\norm{P(x-y)},\norm{P(x+y)}\}\qquad (x,y\in X).
\]
It is positive precisely under (7).
\end{thm}
\begin{proof}
For real numbers $\xi,\eta$ the square of $|\xi|-|\eta|$ is the
smaller of $(\xi-\eta)^2$ and $(\xi+\eta)^2$. Consequently, for
$u=x-y$ and $v=x+y$ the squared data distance is
\[
       \min_{S\subset I}\big(\norm{M_Su}_2^2+\norm{M_{S^c}v}_2^2\big).
\]
Each term is at least $(a_S^2+a_{S^c}^2)
\min\{\norm{Pu}^2,\norm{Pv}^2\}$. Conversely, fix a minimizing partition
and approach the two infima independently with $\norm{Pu}=\norm{Pv}=1$.
Taking $x=(u+v)/2$ and $y=(v-u)/2$ proves optimality. Finally,
$a_S>0$ is equivalent to $\ker M_S\subset\ker P$. For the less immediate
direction factor $P$ through the finite-dimensional range of $M_S$.
There are only finitely many partitions.
\end{proof}

A feasible fit at noise radius $\sigma$ incurs target error at most
$2\sigma/c_*$ up to one common sign if $c_*>0$. For instance, with
$x=(x_0,w)\in\R^2$ and $M(x)=(w,2w)$ the full state is undetermined,
while the formula gives $c_*=\sqrt5$ for the target $w$.
Adding repeated time points that see only $x_0$ cannot improve this
worst-case constant.

\sub{Complex intensities}\label{intensities}
For finite-dimensional complex parameters define $\mathcal A(X)_i=m_i^*Xm_i$ for measurement rows $m_i^*$. Replace (7) by the condition
\[
 X=zz^*-z'z'^*,\quad \mathcal A(X)=0\quad\Longrightarrow\quad PXP^*=0 .
\]
Both implications follow by expanding the two intensity vectors and observing that equal rank-one positive matrices determine their factors up to a unit scalar, including the zero case. A lower bound $\norm{\mathcal A(X)}\ge c\norm{PXP^*}_{F}$ on these differences gives stability in the lifted target. Uniform recovery of vectors from intensities near zero needs separate treatment because the data scale quadratically.

\section{Identifying a continuous evolution}\label{identify}
\begin{problem}[System identification]
When do partial trajectories from known starting states determine the
generator in the given coordinates?
\end{problem}

The distinction between fixed coordinates and identification up to
similarity is essential. Even a minimal realization can have several
coordinate descriptions compatible with the same experiment. The
criterion below uses dense time sampling on the whole positive half-line.
Section~\ref{clocks} gives a finite experiment for a smaller target.

Let $T(t)$ be an unknown $C_0$-semigroup on $H$, $C:H\to Y$ a known bounded sensor, and $D$ the closed linear span of calibrated initial states. Suppose $CT(t)d$ is known for those probes at a dense set of times in $[0,\infty)$. By continuity and linearity we know it for all $t\ge0$ and all $d\in D$. Define
\[
 R=\overline{\spn}\{T(t)d:t\ge0,\ d\in D\},\qquad
 N=\bigcap_{t\ge0}\ker CT(t).
\]

\begin{thm}[Identification in fixed coordinates]\label{th:identify}

Among all strongly continuous semigroups on the same Hilbert space, the data identify the semigroup and hence its generator exactly if and only if
\[
 \boxed{\quad R=H,\qquad N=\{0\},\qquad
             D=H\ \text{or}\ \ker C=\{0\}.\quad} \tag{8}
\]
This is an exact-data assertion. No bound on the norm of an inverse sensor is required.
\end{thm}
\begin{proof}
Let $U$ be a second compatible semigroup. If $D=H$, then for all $x,s,t$,
\[
 CT(s)U(t)x=CU(s)U(t)x=CT(s+t)x=CT(s)T(t)x .
\]
Thus $N=0$ gives equality. If $C$ is injective, the two orbits agree on every probe, and the semigroup law makes $T(s)$ and $U(s)$ agree on every $T(t)d$. Use $R=H$ and continuity.

Conversely let $G$ generate $T$. If $R\ne H$, take a nonzero bounded rank-one $K$ zero on $R$. By the bounded perturbation theorem \cite[Chapter III]{EN}, the operator $G+K$ generates a different semigroup $U$ with $U(t)-T(t)=\int_0^t U(t-s)KT(s)\dd s$ in the strong sense. It agrees on all probes. If $N\ne0$, choose $K\ne0$ with range in $N$ and use the other Duhamel formula $\int_0^t T(t-s)KU(s)\dd s$. All observed outputs agree. These formulas follow by the convergent perturbation series, whose $n$th term on $[0,L]$ is bounded by $M^{n+1}\norm K^n L^n/n!$ for $M=\sup_{t\le L}\norm{T(t)}$.

Finally suppose $D\ne H$ and $\ker C\ne0$. Take a nonzero small rank-one $K$ vanishing on $D$ with range in $\ker C$. Then $S=I+K$ is invertible and $U(t)=ST(t)S^{-1}$ gives the same data. Equality $U=T$ would imply $CT(t)Sx=CT(t)x$ and hence $S=I$ by $N=0$. This is impossible. The generator is determined by the strong derivative at zero on the vectors where it exists.
\end{proof}
\begin{cor}[One unknown initial state]\label{cor:single}
Suppose the data consist of a single record $CT(t)x_0$ at the dense
set of times. They determine $x_0$, the unrestricted semigroup in
the given coordinates and its generator graph jointly if and only if
$C$ is injective and the orbit of $x_0$ has dense linear span.
\end{cor}
\begin{proof}
If $C$ is injective, the value at zero or its limit determines $x_0$.
Theorem~\ref{th:identify} applies with $D=\spn\{x_0\}$. Conversely,
joint uniqueness implies uniqueness with the start fixed, so (8)
gives a dense orbit span. If $C$ fails to be injective, (8) also
requires $D=H$. A single vector spans a closed subspace of dimension
at most one. In that case a noninjective $C$ must be zero and $N=H$
contradicts (8).
\end{proof}

\begin{ex}
For $T(t)=\operatorname{diag}(1,e^t)$, $x_0=(1,1)$ and
$C(a,b)=a+b$, the reachable span is full and the observations separate
all states. Yet interchanging the two coordinates fixes both the probe
and the sensor and conjugates $T$ to a different group. This demonstrates
the last obstruction in (8) even with exact observations at every time.
\end{ex}

\sub{Reading the generator domain from dense times}\label{sec:generator}
Let $S$ be the set of observation times in Theorem~\ref{th:identify}.
After the evolution has been identified, its generator graph is exactly
\[
 \left\{(x,v):\lim_{\substack{t\downarrow0\\t\in S}}
              \frac{T(t)x-x}{t}=v\right\}.
\]
The forward implication follows by restriction. Conversely fix
$\varepsilon>0$. On the positive sampled times sufficiently near zero,
the quotient is within $\varepsilon/2$ of $v$. Continuity at each
strictly positive time and density put the quotient within the closed
$\varepsilon/2$ ball throughout that punctured interval. This proves
the full right derivative, including domain membership. This use of
density requires access to the recovered state maps. Taking derivatives
of the raw sensor values alone could lose components in $\ker C$.

\subsection{A proof without generators}\label{sec:projection}
For completeness, here is a second proof of necessity that works directly
with the measured orbits. It explains the approach taken in the formal
proof. Suppose the experiment identifies $T$ and $P$ is a bounded
projection with either of the two properties
\[
    PT(t)d=0\quad(t\ge0,\,d\in D),\qquad\text{or}\qquad
    CT(t)P=0\quad(t\ge0).
\]
Then $P=0$. Indeed $S=I-2P$ is an involution and $ST(t)S$ gives the
same measurements. In the first case $S$ fixes the probes and their
orbits. In the second, $CS=C$ and $CT(t)S=CT(t)$. By identification
$S$ commutes with $T(t)$, so $P$ commutes as well. Both families
\[
          T(t)(I-P)+P,\qquad T(t)(I-P)+e^tP
\]
are now strongly continuous semigroups with the same observations as
$T$. Their values at $t=1$ can coincide only if $P=0$. Projecting onto
$R^\perp$ or $N$ proves the first two conditions in (8).

For the last condition, suppose a continuous linear functional $f\ne0$
annihilates $D$ and $0\ne y\in\ker C$. Let $Kx=f(x)y$, so $K^2=f(y)K$.
If $f(y)=0$, use $S=I+K$ and $S^{-1}=I-K$. Otherwise use the involution
$S=I-2K/f(y)$. Each fixes all probes and satisfies $CS=C$. The same
conjugacy argument as before forces $S=I$, a contradiction. This proof
also applies to real Banach spaces, since failure of totality produces
a rank-one projection by Hahn--Banach and a nonzero unobservable vector
spans a complemented line. In the complex case the argument can be
made with complex-linear maps throughout.

\section{Visible Jordan orders and two sampling clocks}\label{jordan}
\begin{problem}[Visible spectra]
Which factors of a minimal polynomial survive partial observation of
non-diagonalizable dynamics? How are recurrence and shift methods related?
\end{problem}

Our starting points are the Krylov approach of Aldroubi and
Krishtal \cite{AK} and the work of Cheng and Tang \cite{CT} on partially
observed affine systems, including Jordan blocks. The primary factors
below explain the sample count. We use the same argument to reconstruct
the visible generator spectrum from a grid of mixed times.

Let $A$ be a complex $d\times d$ matrix and $C$ a sampling matrix. For each eigenvalue $\lambda$ let $P_\lambda$ be the primary spectral projector, $N_\lambda=(A-\lambda I)|_{P_\lambda H}$ and define
\[
 h_\lambda=\min\{k\ge0:C(A-\lambda I)^kP_\lambda=0\},\quad
 h_\lambda(x)=\min\{k\ge0:C(A-\lambda I)^jP_\lambda x=0\ \forall j\ge k\}.
\]
The second definition requires all later powers because an individual coefficient can vanish in the middle of a chain. Order zero means invisibility.

Let $p_C^A$ denote the monic polynomial of least degree satisfying
$Cp(A)=0$, and $p_{C,x}^A$ the one satisfying $Cp(A)A^jx=0$ for
all $j\ge0$. Write $p_A$ for the minimal polynomial of $A$.
\begin{prop}[Visible orders]\label{prop:order}
The two polynomials are given by
\[
 \boxed{\quad p^A_C(z)=\prod_\lambda(z-\lambda)^{h_\lambda},\qquad
          p^A_{C,x}(z)=\prod_\lambda(z-\lambda)^{h_\lambda(x)}.\quad} \tag{9}
\]

In particular $p^A_{C,x}\mid p^A_C\mid p_A$, and the first two
polynomials coincide outside a finite union of proper subspaces.
\end{prop}
\begin{proof}
On a primary component a nonzero polynomial of vanishing order $k$ evaluates to $N_\lambda^k V$ with $V$ a nonzero scalar times $I$ plus a commuting nilpotent correction. Thus $V$ is invertible by a finite geometric series. Consequently $Cp(A)=0$ requires and suffices that $k\ge h_\lambda$ on every component. For the trajectory, work on the cyclic space $\spn\{A^j x\}$. Its primary parts are spanned by $N_\lambda^jP_\lambda x$, since the projectors are polynomials in $A$ by coprime factorization. The same argument there gives the second formula and divisibility $p^A_{C,x}\mid p^A_C\mid p_A$.

For $h_\lambda>0$, the exceptional vectors lie in the proper kernel of $C(A-\lambda I)^{h_\lambda-1}P_\lambda$. The union of these finitely many kernels has measure zero.
\end{proof}

\sub{Constructing the projector and testing a generic probe}
Here are two ways to check the preceding proof without assuming
Jordan coordinates. Write $\chi_A=L^m q$ where $L=z-\lambda$ and
$q(\lambda)\ne0$. Choose $u,v$ with $uL^m+vq=1$ and put $e=vq$.
Then $P=e(A)$ commutes with $A$, maps into $\ker L(A)^m$ and fixes
that kernel. In particular $P^2=P$. For any divisor $p$ of $\chi_A$,
\[
     p\mid qL^k\quad\Longleftrightarrow\quad p\mid eL^k .
\]
The reverse implication uses $qL^k=uL^k\chi_A+qL^ke$.
Applying the ideal test below identifies the visible order with
the first level at which every later power of $A-\lambda I$ on
$Px$ has zero measurement. Indeed polynomials in $A$ are exactly
polynomials in $A-\lambda I$. With all probes available only level
$k$ needs testing, since the later powers can be absorbed into the probe.

For the second test, let $p=p_C^A$. For each proper monic divisor $q$
of $p$ define
\[
 E_q=\{x:C b(A)q(A)x=0\text{ for every polynomial }b\}.
\]
There are finitely many such divisors, by factoring $p$ over $\C$.
Each $E_q$ is proper since $Cq(A)=0$ would imply $p\mid q$.
A probe loses an order exactly when it belongs to their union.
In one direction take $q=p_{C,x}^A$. In the other use
$p_{C,x}^A\mid q$. A finite union of proper subspaces cannot cover a
complex vector space. This includes $p=1$, with empty exceptional set.

\sub{A basis-free test for the order}\label{sec:strip}
A computationally useful alternative to forming $P_\lambda$ uses any
known annihilator $r$ of $A$, for instance the characteristic polynomial.
For a probe set $D$ put
\[
 \mathcal I_D=\{p:Cq(A)p(A)x=0\text{ for every }x\in D,\ q\in\C[z]\}.
\]
This is an ideal containing $r$ by commutation. Its monic generator
$p_D$ is $p_C^A$ for $D=H$ and $p_{C,x}^A$ for $D=\{x\}$. Thus
$p_D\mid p_C^A\mid p_A$ even for a defective matrix. At a test point
$\lambda$ write $r=q_\lambda(z)(z-\lambda)^m$ with
$q_\lambda(\lambda)\ne0$.
\begin{prop}\label{prop:strip}
The multiplicity of $\lambda$ in $p_D$ is the least $k\ge0$ such that
\[
 CA^n q_\lambda(A)(A-\lambda I)^k x=0
       \quad(x\in D,\quad 0\le n<d).
\]
\end{prop}
\begin{proof}
By Cayley--Hamilton these powers span all polynomial evaluations.
Hence the test means $p_D\mid q_\lambda(z)(z-\lambda)^k$.
Write $r=p_D b$. Multiply both sides of the divisibility by $b$ and
cancel $q_\lambda$. This leaves $(z-\lambda)^m\mid b(z)(z-\lambda)^k$,
or $m\le\operatorname{ord}_\lambda b+k$, as claimed.
\end{proof}
The test permits invisible components and a zero eigenvalue. It avoids
assuming that a single nonzero measurement at the start of a chain
detects its order.

\begin{prop}[Finite recurrence test]\label{prop:rec}
Suppose a vector sequence $y_j$ has a monic recurrence of degree at most
$r$. Its first $2r$ values determine the minimal monic recurrence.
\end{prop}
\begin{proof}
Given $y_0,\ldots,y_{2r-1}$, choose the least $m\le r$ for which
\[
           y_{i+m}+\sum_{k<m} a_k y_{i+k}=0,\qquad 0\le i<r.
\]
The residual sequence obeys every recurrence of $y$, because shifts commute. Its first $r$ zeros propagate to all indices. Two monic solutions at the minimal degree would differ by a lower-degree annihilator. For zero data take polynomial one. Thus $2r$ samples suffice. Setting $r$ to the number of distinct visible eigenvalues would fail on long chains.
\end{proof}
For $y_j=CA^jx$, one can always use $r=d$. For example
$A=\left(\begin{smallmatrix}\lambda&1\\0&\lambda\end{smallmatrix}\right)$,
$C=(1,0)$ and $x=(0,1)^T$ give order two for a single eigenvalue.

For an explicit link to the measured prefix, take $\dim H\le r$ and
$\deg p\le r$. Applying Cayley--Hamilton to the test defining
$\mathcal I_{\{x\}}$ gives the equivalence
\[
   p_{C,x}^A\mid p\quad\Longleftrightarrow\quad
   \sum_{i=0}^r p_i\,CA^{n+i}x=0\quad(0\le n<r).
\]
In particular, for two systems sharing a prefix of length $2r$, take
each monic generator in the other's test. Mutual divisibility gives
equality, even if the state dimensions differ.

\sub{What a noisy recurrence fit certifies}\label{sec:fit}
For the equation $Hc=y$ obtained by stacking the recurrence rows,
assume $\norm{Hv}\ge s\norm v$. Suppose
$\norm{H-\widetilde H}\le\delta<s$, $\norm{y-\widetilde y}\le e$
and $\norm{\widetilde H\widehat c-\widetilde y}\le\eta$. Then
\[
  \norm{\widehat c-c}\le
     \frac{\eta+e+\delta\norm c}{s-\delta}.
\]
Indeed $\widetilde H$ has lower bound $s-\delta$ and its residual at
$c$ is at most $e+\delta\norm c$. The triangle inequality gives the
claim. This is a bound on coefficients at a fixed order. Splitting a
multiple root is a separate conditioning issue. For simple nodes
Proposition~\ref{prop:isolation} gives a direct test on the moments.

\subsection{A mixed grid for continuous time}\label{clocks}

A single clock of spacing $h$ cannot separate the scalar generators $\lambda$ and $\lambda+2\pi i/h$.

\begin{thm}[Mixed sampling times]\label{th:clocks}
For a complex $d$-dimensional generator $G$, a linear sensor $C$ and an
initial state $x$, fix $h,k>0$ with $h/k$ irrational. The samples
\[
                  y_{nm}=Ce^{(nh+mk)G}x,\qquad 0\le n,m<2d. \tag{10}
\]
determine every eigenvalue $\lambda$ of $G$ with $h_\lambda(x)>0$ and
its order $h_\lambda(x)$, where the orders are computed for $G$.
\end{thm}

\begin{proof}[Proof by equality of continuous records]
Compare two explanations of the data with dimensions $d_1,d_2\le d$,
allowing different generators, sensors and initial states. On their
direct sum let $T(t)$ be the block diagonal group of the two
exponentials, $P$ the difference of the sensors and $v$ the pair of
initial states. The measured difference is $PT(t)v$. Put $U=T(h)$,
$V=T(k)$. Since $d_1+d_2\le 2d$, Cayley--Hamilton first in $U$ and
then in $V$ shows that $PU^nV^m v=0$ for all $n,m\ge0$.
Define
\[
 W=\bigcap_{n,m\ge0}\ker(PU^nV^m),\qquad
 S=\{t\in\R:T(t)W\subset W\}.
\]
The space $W$ contains $v$, and $S$ contains $h,k$ and is closed under
addition. For $t\in S$, the restriction of $T(t)$ to $W$ is injective
and therefore onto, so $-t\in S$. This is where finite dimension is
essential. The subgroup generated by $h,k$ is dense since $h/k$ is
irrational. Thus $PT(t)v$ is zero on a dense set, hence everywhere.
In particular the observations coincide at \emph{every} real time.

Differentiate the two equal records successively at zero. Their
generator moments $C G^j x$ agree for all $j$. The preceding finite
prefix test gives equality of the two monic trajectory polynomials.
Their roots and multiplicities are exactly the visible eigenvalues
and orders. This proves uniqueness independently of the choice of
coordinates made during reconstruction.
\end{proof}

\begin{ex}[Two clocks which separately record only zeros]\label{ex:blind}
One might ask whether it suffices to take all the samples on each
of the two axes. Even in dimension four the answer is negative.
Consider
\[
 f(t)=(1-e^{2\pi i t})(1-e^{2\pi i t/\sqrt2}).
\]
Expansion gives four distinct exponentials. Thus $f$ is the scalar
output of a diagonal system with four visible eigenvalues, each
simple. Nevertheless $f(j)=f(k\sqrt2)=0$ for all integers $j,k$.
At the mixed times we obtain
\[
 \abs{f(j+k\sqrt2)}
   =4\abs{\sin(\pi k\sqrt2)\sin(\pi j/\sqrt2)} .
\]
Every entry with $j,k\ge1$ is strictly positive in modulus. A single
interior entry therefore distinguishes this record from the zero
record, whereas the two infinite sequences on the axes do not.
\end{ex}

\begin{figure}[htbp]
\centering
\wolframfigure{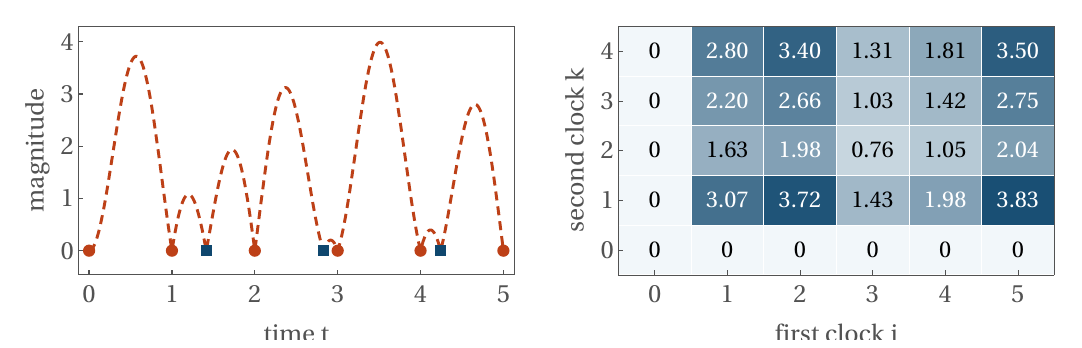}
\caption{The record of Example~\ref{ex:blind}. The marked points
on the left are the samples on the two clocks. On the right are
the magnitudes at $j+k\sqrt2$, rounded to two decimal places.
The zeros on the two axes are exact.}
\label{fig:clocks}
\end{figure}

\sub{Reconstruction by a Hankel matrix}
Let $U=e^{hG}$, $V=e^{kG}$, $R=\spn\{U^iV^j x:i,j\ge0\}$ and $N=\{v\in R:CU^iV^jv=0\ \forall i,j\ge0\}$. Both are invariant under $U,V$. By Cayley--Hamilton, both index ranges in these definitions can be reduced to $0,\ldots,d-1$.

Stack the sensor outputs as column vectors. Form a matrix $H$ with column $(i,j)$ equal to the stack of $y_{a+i,b+j}$ over $0\le a,b<d$, for $0\le i,j<d$. Form $H_1,H_2$ by adding one to the first or second time index. All entries occur in (10). The map $v\mapsto(CU^a V^b v)_{a,b<d}$ identifies $R/N$ with the column space of $H$. In particular
\[
       \widehat U(Hc)=H_1 c,\qquad \widehat V(Hc)=H_2 c
\]
are well-defined and computable by selecting independent columns. This is the common shift calculation behind the annihilator, a Hankel pencil and a subspace method such as ESPRIT.

\sub{Why the shifted matrices give unique maps}
There is a direct argument using the finite-grid uniqueness lemma,
without choosing a basis on the quotient. Write $P$ for synthesis by
the $d^2$ vectors $T(ih+jk)x$ and $Q$ for analysis by the $d^2$ maps
$CT(ah+bk)$, where $T(t)=e^{tG}$. For any real $s$ put
$H_s=QT(s)P$, so $H_0=H$ and the two shifted matrices above are
$H_h,H_k$. For any coefficient vector $c$,
\[
 H_0c=0\quad\Longrightarrow\quad CT(t)Pc=0\quad(t\in\R)
                 \quad\Longrightarrow\quad H_sc=0 .
\]
The first implication applies the grid argument to the state $Pc$.
Apply the same argument to $x$ with the quotient map onto
$H_{\rm state}/\ran P$ as sensor. It follows that $T(t)x\in\ran P$
for every real $t$. Applying this to each column proves
$T(s)\ran P\subseteq\ran P$. Hence $\ran H_s\subseteq\ran H_0$.

Choose any linear right inverse $J$ for $H_0$ onto its range.
Then $\widehat T(s)=H_sJ$ on $\ran H_0$ is independent of $J$ by
the kernel inclusion, and satisfies $\widehat T(s)H_0=H_s$.
This identity gives uniqueness. If $Pa=T(t)Pc$, it gives
\[
 \widehat T(s)\widehat T(t)H_0c
 =\widehat T(s)H_0a=H_sa=H_{s+t}c .
\]
Thus the two recovered shifts lie in a common group, even when
the Hankel matrix is singular. The argument is about well-definedness.
The measured rectangle directly supplies $H_0,H_h,H_k$.

To identify the group on the column space, take a linear left
inverse $L$ of its inclusion into the observation stack. With $P,Q,J$
as above we have $\widehat T(t)=LQT(t)PJ$. Differentiating at zero
gives $B=LQGPJ$. The group law yields
$\widehat T'(t)=B\widehat T(t)$. Differentiating
$e^{-tB}\widehat T(t)$ now gives zero, so $\widehat T(t)=e^{tB}$.
This proves existence of the generator on the column space without
requiring the observations to determine $L,Q,G,P$ or $J$ individually.

On the original state space the two shifts generate exactly the operator algebra of $G$.
Here is a proof that avoids choosing logarithms. It works in any
finite-dimensional complex Banach algebra. Put
$\mathcal B=\C[U,V]$ and $E(t)=e^{tG}$. If $E(t)\in\mathcal B$,
left multiplication by $E(t)$ is an injective endomorphism of
$\mathcal B$, hence is surjective there. Its preimage of the
identity is $E(-t)$. The times for which $E(t)\in\mathcal B$
therefore form a subgroup containing $h,k$. Continuity and closedness
give $E(t)\in\mathcal B$ for every real $t$. Differentiation at zero
gives $G\in\mathcal B$. Conversely $\C[G]$ is closed and contains
every partial sum of the exponential series. We conclude that
\[
                  \C[U,V]=\C[G].
\]
This argument also proves uniqueness of a common generator on fixed
coordinates. Two exponential groups agreeing at $h,k$ agree on
their integer span and hence everywhere. Differentiation gives the
same generator. In particular, the scalar map
$\lambda\mapsto(e^{h\lambda},e^{k\lambda})$ is injective.

To make the quotient argument explicit, its minimal polynomial is the
least monic $p$ for which $p(G)R\subset N$. Since
$\C[U,V]=\C[G]$, the space $R$ is the $G$-cyclic space of $x$.
Commutation therefore makes this condition equivalent to
$Cp(G)G^jx=0$ for every $j\ge0$. Proposition~\ref{prop:order} now applies.
If $H=0$ there are no visible eigenvalues.

\sub{Intersections of kernels and a finite logarithm}\label{sec:log}
There is an explicit reconstruction that does not require simultaneous
triangularization. Write $B$ for the generator on $\ran H$.
It is induced by $G$ on $R/N$, since $R$ and $N$ are invariant under
$\C[U,V]=\C[G]$. In particular $\widehat U=e^{hB}$ and
$\widehat V=e^{kB}$. For a candidate $\lambda$ set
\[
 A=B-\lambda I,\qquad D_t=e^{tA}-I,\qquad
 D_h=e^{-h\lambda}\widehat U-I,\quad D_k=e^{-k\lambda}\widehat V-I .
\]

\begin{prop}[Joint kernel test]\label{prop:joint}
For every $m\ge1$,
\[
       \boxed{\quad\ker D_h^m\cap\ker D_k^m=\ker A^m.\quad}
\]
For any $x$ in this intersection one has
\[
 Bx=\lambda x+\frac1h L_{m-1}(D_h)x,\qquad
 L_n(D)=\sum_{j=1}^n\frac{(-1)^{j+1}}{j}D^j .
\]
In particular the test gives each level of the primary space directly
from the two shifts.
\end{prop}

\begin{proof}
If both shifts $e^{hA}$ and $e^{kA}$ fix $x$, so does $e^{tA}$ for
all $t$ by density. Differentiating at zero gives $Ax=0$.
More generally, suppose $D_h^p x=D_k^q x=0$. We first show that
$A^{p+q}x=0$ by induction on $p+q$. If either exponent is zero,
$x=0$. Otherwise both $D_hx$ and $D_kx$ satisfy the hypotheses
with the corresponding exponent reduced by one, because the shifts
commute. Thus $A^{p+q-1}x$ is fixed by both shifts. The first
observation proves the claim.

We next prove that $A^j x=0$ implies $D_t^j x=0$ for every $t$.
The case $j=0$ is immediate. Commutativity gives
\[
 \frac{\mathrm d}{\mathrm dt}D_t^{j+1}x
      =(j+1)e^{tA}D_t^j Ax .
\]
If $A^{j+1}x=0$, induction applied to $Ax$ makes this derivative zero.
Its primitive $D_t^{j+1}x$ vanishes at zero. In the same way, summing
the derivatives in the finite logarithm gives
\[
 \frac{\mathrm d}{\mathrm dt}L_n(D_t)x
     =Ax-(-1)^n D_t^n Ax .
\]
If $A^{n+1}x=0$, the remainder vanishes. Evaluation at zero now gives
$L_n(D_t)x=tAx$.

For $x$ in the joint kernel of order $m$, the first argument gives
$A^{2m}x=0$. On the entire cyclic subspace generated by $x$ under
$A$ the last identity holds with $n=2m-1$. Since $L_n(D_h)$ has
a factor $D_h$ commuting with the remaining factor,
$h^m A^m x=L_n(D_h)^m x=0$. This proves the reverse inclusion.
Using $n=m-1$ gives the displayed formula, including $m=1$.
\end{proof}

To find the candidates, take the two finite lists of nonzero
eigenvalues of $\widehat U,\widehat V$. For every pair $(u,v)$ keep
it precisely when
$\ker(\widehat U-uI)\cap\ker(\widehat V-vI)\ne0$.
This intersection is $B$-invariant, so a retained pair has a common
eigenvector of $B$ with $e^{h\lambda}=u$ and $e^{k\lambda}=v$.
Conversely every eigenvector of $B$ supplies such a pair.
Enumerating the logarithms of $u$ in both directions and testing
the second equation therefore terminates for each retained pair
in exact arithmetic. Scalar injectivity gives uniqueness.
At each recovered $\lambda$, the first $m$ at which the joint
kernel stabilizes is the largest visible Jordan block size.
The dimension of $\ran H$ bounds this size. Taking that bound in
the formula reconstructs $B$ on every primary space. There is no
uniform bound on the logarithm search.

To read the result directly from the samples, let $c_0$ select column
$(0,0)$, set $x_0=Hc_0$ and let $D$ read entry $(0,0)$ of an
observation stack. For every real $t$,
\[
              De^{tB}x_0=D H_t c_0=Ce^{tG}x .
\]
Thus the monic trajectory polynomial computed from $(B,D,x_0)$
equals that of $(G,C,x)$ by the record-uniqueness argument. Its
roots and multiplicities recover the requested visible orders.
The construction works even when the column space is zero. In that
case the polynomial is one and the visible list is empty.

\begin{rem}[Stability]

There is no uniform inverse on unbounded imaginary frequencies. Integers $n$ of arbitrarily large size make $nk/h$ arbitrarily close to an integer. The generators $0$ and $2\pi i n/h$ then have arbitrarily close samples on the whole fixed rectangle with $C=x=1$. Finite noisy identification needs spectral and conditioning restrictions.

This is an application of simultaneous
recurrence on the circle. For a different, structured noise model on a
finite cyclic grid see Cai, Huang, Wang and You \cite{Robust}.
\end{rem}

\begin{ex}[One collision and one Jordan chain]
With $h=1$, $k=\sqrt2$, $\lambda=-0.07+0.35i$ and
$\mu=\lambda+2\pi i$, consider
\[
       y(t)=(1+0.4t)e^{\lambda t}+0.7e^{\mu t}.
\]
At integer times this is $(1.7+0.4t)e^{\lambda t}$. The two clocks give
distinct joint eigenvalue pairs with orders two and one. Their mixed
Hankel matrix has rank three by the quotient construction. The numerical
example in the supplement verifies that rank and the two shifted spectra.
At orders one, two and three the joint kernel dimensions are $(1,2,2)$
for $\lambda$ and $(1,1,1)$ for $\mu$. The other tested alias
$\lambda-2\pi i$ gives $(0,0,0)$. In the column coordinates obtained
by singular value decomposition, the generator computed from the
finite logarithms agrees to within $10^{-10}$ in Frobenius norm with
the matrix obtained by differentiating the given signal.
\end{ex}

\section{Scope of the answers}
The finite-window question admits a positive theorem for bounded-argument
normal powers and a negative example for strongly continuous groups.
Proposition~\ref{prop:span} tests completeness, and
Theorem~\ref{th:cuts} characterizes arbitrary frame sampling sets by
finite matrices with common constants. The constants must work in every dimension. The counting rule has the extra hypotheses of
Theorem~\ref{th:annuli}.

In the forcing questions, the unknown initial state matters even when
the eventual forcing can be read stably. The two collision examples show
why extra assumptions are necessary for transient and subinterval
recovery. Theorems~\ref{th:bounded} and \ref{th:observer} give different
ways to handle unknown starts. The former is an exact criterion for
linear models in a Hilbert data norm. The latter gives a sufficient
condition for nonlinear dynamics, even with an expanding state. It
does not characterize all nonlinear systems admitting recovery.

The final two questions distinguish identification in fixed coordinates
from identification of a visible spectrum. Only the visible part can be
read in general from a single probe. The mixed grid determines that part
under a dimension bound. Without limits on the imaginary frequencies
one cannot deduce a uniform inverse estimate from this uniqueness proof.
These distinctions delimit the models solved here. In particular the
open-ended requests for more general source and sampling theories
admit refinements beyond these results.

\appendix
\section{Scope and reproducibility of the Lean 4 certification}\label{formal}
The companion archive \code{IWOTA-Lean-v9.zip} contains the formal
results for the seven questions in this paper. The version of
25 December 2026 uses Lean 4.28.0 and Mathlib v4.28.0. The Lean
kernel replayed the proofs of 870 theorems and 28 lemmas in 69
source modules. The only axioms that occur in their dependency
reports are \code{propext}, \code{Classical.choice} and \code{Quot.sound}.
No proof uses a placeholder or an additional axiom.

All 37 numbered theorems, propositions, corollaries and lemmas have
formal counterparts, as do the five examples and five remarks.
The comparison also covers 18 supplementary arguments and figures,
including the circle construction in Proposition~\ref{th:circle}
and the perturbation argument for Theorem~\ref{th:identify}.
The kernel checks each formal proof. Matching the formal and
printed results requires comparing their hypotheses and conclusions.

\begin{center}
\small\vspace{4pt}
\renewcommand{\arraystretch}{1.08}
\setlength{\tabcolsep}{8pt}
\begin{tabular}{@{}lrrrr@{}}
\toprule
& \multicolumn{3}{c}{Numbered statements in the paper} & Lean\\
\cmidrule(lr){2-4}
Section & Results & Examples & Remarks & proofs\\
\midrule
2. Observation windows       &  3 & 0 & 2 & 157\\
3. Powers and frames          &  5 & 1 & 0 & 197\\
4. Source recovery            & 10 & 1 & 2 & 238\\
5. Burst detection            &  7 & 0 & 0 & 126\\
6. Nonlinear and phaseless data & 5 & 0 & 0 & 34\\
7. System identification      &  2 & 1 & 0 & 44\\
8. Visible spectra            &  5 & 2 & 1 & 102\\
\midrule
Total                         & 37 & 5 & 5 & 898\\
\bottomrule
\end{tabular}\par\vspace{4pt}
\end{center}

The last column counts theorems and lemmas in the archive, including
intermediate results and exact comparisons of recorded numerical
values. Each declaration is counted once. Below we omit the common
prefix \code{Sampling} and indicate where each formal argument begins.

\subsection{Observation windows}\label{ap:windows}
For Theorem~\ref{th:window}, \code{Window.transfer} starts with a
semigroup analytic in operator norm at positive times, a countable
family of sensors and the integral bounds on the initial window.
It proves integrability and both frame bounds on every positive
window. No additional integrability hypothesis at zero is needed.

For finite sensor sets, \code{family_transfer} treats energy sums
and \code{sensor_window} treats their integrals.
The passage to countably many sensors in \code{sum_sensor_window}
uses the equivalence between finite witnesses and convergent sums
in \code{sum_frame_iff}. The quotient argument is
\code{analytic_mem_closed}. The alternative bounded-generator construction
is \code{exponential_window}.

For the principal branch, \code{Multipliers.principal_window}
starts with a bounded measurable symbol, a unitary onto complex
$L^2$ and the forward formula $JU(t)x=\lambda^t Jx$ at nonnegative
times. It derives the zero-time identity and bounds the logarithm.
Theorem \code{Multipliers.forward_window} treats a given measurable
logarithm with the stated one-sided real and two-sided imaginary
bounds on the nonzero part. Theorem
\code{Multipliers.adjoint_multiplier} derives the adjoint formula
used by \code{Multipliers.spectral_coordinates}.
The proof constructs the algebra of bounded measurable functions,
its norming evaluations, the truncations, and the representation on
the state space. The lemma \code{PowerModel.holomorphic} proves the
analytic limit. Theorems \code{integral_frame_iff} and
\code{measured_spectral_window} handle Tonelli, summability and
adjoints.

For a bounded normal operator on a nontrivial complex Hilbert
space, the direct proof in \code{Borel.lean} proceeds as follows.
The theorem \code{Borel.principal_window} takes the operator, a
countable family of vectors, an initial positive
length with integral frame bounds and a new positive length.
The conclusion gives integral frame bounds at the new length.
It uses Mathlib's continuous functional calculus and the scalar measures
of \S\ref{sec:borel}. Theorems \code{Borel.op_mul} and
\code{Borel.op_star} check multiplication and adjoints.
Theorem \code{Borel.principal_one} identifies the operator at time one.
The more general \code{Borel.normal_window} permits a measurable
logarithm on the nonzero spectrum with bounded imaginary part, extended
by zero at spectral zero. Neither argument requires a supplied spectral
coordinate map. The zero space satisfies the inequalities trivially.

The theorem \code{Transport.scalar_translation} constructs a countable
sensor family, verifies the unitary group on complex $L^2(\R)$ and
proves the bounds at length four and failure at length one by
Parseval. The endpoint argument in \S\ref{line} is verified by
\code{Threshold.obstruction}. With the change of speed,
\code{Threshold.sharp} proves Proposition~\ref{th:circle}, including
the strict inequality $L>1/2$.

On $\R/\Z$, \code{HalfCircle.basis} and \code{HalfCircle.coefficients}
give the countable orthonormal basis on the half-circle and the
corresponding Parseval identity. Complementary translates yield
$E_1(f)=\norm f^2/2$ in \code{HalfCircle.period}. Shorter records
miss an entire arc when $L<1/2$. Applying the upper estimate on the
remaining interval gives failure of the lower bound at $L=1/2$.
The equivalence for all $L\ge0$ is \code{HalfCircle.threshold}.

In Remark~\ref{rem:branch}, \code{Branch.choose} supplies the
distinct shifts $\delta_n$ and \code{Branch.eigenline} identifies
the eigenspaces at time one. The function in
\code{Branch.measurable_angles} has values $\delta_n-2\pi n$ on the
eigenvalues and vanishes at their limit point. With the same sensors,
\code{Branch.counterexample} gives energy bounds $1/5$ and $1$ on
$[0,1]$ and no positive lower bound for $0<L<1/2$. The proof of
\code{Branch.decay} applies dominated convergence to the translated
Fourier coefficients of a modulated signal.

For Figure~\ref{fig:rod}, \code{Rod.midpoint} evaluates the three
modes at the sensor. Theorems \code{Rod.determinant} and
\code{Rod.recover} prove positivity of the determinant and uniqueness
of the two visible coefficients. They start with the explicit modes.
For the two unit coefficients, \code{Pictures.peak} gives the unique
maximum of the midpoint reading at $t=(\log 9)/8$.

\subsection{Powers and frames}\label{ap:sets}
Theorem \code{completeness_iff} proves the finite-coefficient test for
density in Proposition~\ref{prop:span}. Theorems \code{Gram.pinv_spec},
\code{Gram.gram_solve} and \code{Gram.residual} verify the projection
formula with dependent columns allowed. Theorem \code{Gram.complete_iff}
proves the least-upper-bound criterion for each unit vector of a total
family, including when individual finite Gram matrices are singular. Theorems \code{dense_cut_iff},
\code{compact_cut_iff} and
\code{orbit_cut_iff} check both implications of the finite witness
criterion for inner products with an arbitrary family of Hilbert vectors.
Theorem \code{finite_matrices_iff} starts with an orthonormal
family of dense span, forms the compact spheres and proves both
directions for all finite sets of coordinate columns. It expands
the measurement sums and the squared norm in the trial coefficients.
Specializing to $v(t)=A^tg$ gives the quadratic inequalities in
Theorem~\ref{th:cuts}. Lean takes the complex inner product linear
in its second variable, so the order in the matrix entries reverses.
Theorems \code{good_centre} and \code{block_localization} check the
selection and finite quadratic-form estimates in the two other tests.
Theorems \code{Nested.finite_tests} and \code{Nested.initial_tests}
give the nested witnesses and the test by initial segments when only
finitely many sample times precede each sample.
Theorem \code{Modes.gram_decay} derives the two-scale estimate
for every finite sample set in Corollary~\ref{cor:width}.

For Theorem~\ref{th:annuli}, the endpoint is \code{Annuli.carleson}.
Its inputs are the real eigenvalues in $(0,1)$ in strictly increasing
order, a common lower bound on all finite Carleson subproducts, a total
orthonormal system, the bounds on the generating vector, the
diagonal orbit formula and a uniform unit-interval count.
The conclusion is an equivalence between the Hilbert-space frame
inequalities, including summability, and (1) with the cardinality
of the actual set of times in the closed window.
The symbols in Lean start at index zero.
The proof uses \code{Annuli.log_step} and \code{Annuli.normalize}
for the change of variables and \code{Annuli.frame_iff} for the
dense-set argument. The estimates \code{Annuli.upper} and
\code{Annuli.necessary} give the upper bound and necessity.

In the converse, \code{Counting.pick} chooses the normalized row using
finite unions of windows and individual sample tests. Theorem
\code{Limits.extract} obtains a nonzero holomorphic limit, with
\code{Scales.scaled_mass} supplying the required uniform estimates.
Theorems \code{Scales.escaping_rows} and \code{Scales.fixed_rows} cover
the two alternatives for the selected coordinate. The first uses
\code{Scales.no_concentration}, the second uses the finite zero
estimate in \code{Zeros.finite_decay}. Theorem \code{Counting.lower}
combines them. The earlier infinite-series test
\code{Zeros.surviving_rate} is an alternative to the finite
polynomial argument.

Theorem \code{Blocks.frame_iff} proves the passage in
\S\ref{sec:assembly} from one width of local tests to a frame and
the converse. The block decomposition with dense algebraic sum,
Pythagoras identity, square-summable block measurements, and
summable envelope with finite first moment are inputs.
Theorems \code{Blocks.count_pairs} and \code{Blocks.assembly}
compute the window overlaps and the loss. Theorem
\code{Adaptive.adaptive_iff} derives (2) in both directions from
an orthonormal family of dense span and the measured vectors.
\code{Columns.rows} proves square summability of the Gram rows.
\code{Tails.cut_spec} proves existence and minimality of the successive
cuts. The tail inequality is tested on all finite subrectangles, which
is equivalent for nonnegative entries. \code{Tails.index_spec}
locates each coordinate. \code{Localized.rectangle} and
\code{Adaptive.decay} give the off-diagonal estimate, while
\code{Tails.weighted} computes $M+6$. The block tests use lower
bounds on finite quadratic forms, with no eigenvector choices.

For (3), \code{Fixed.width_iff} starts with positive nonincreasing
rates, the $m$-step decrease, nonnegative times and the normalized
coordinate moduli. \code{Fixed.bounded} builds square-summable
columns from finite diagonal sums. \code{Radial.ordered} proves
the full Gram estimate and \code{Radial.sums} verifies the two
summability conditions. \code{Localized.sufficient} groups arbitrary
finite supports by block, and \code{Columns.to_frame} extends the
bounds to the original space. Theorem \code{Weights.diagonal_iff}
transfers the frame property in both directions once the coordinate
ratios are bounded above and away from zero. For the extra zero
eigenvalue, the only row involving the new coordinate $z$ is of
the form $Jx+bz$. Theorem \code{ZeroMode.criterion} proves that
the augmented family is a frame exactly when $b\ne0$ and the
remaining family is a frame on the original space. Theorems
\code{Orbit.width} and \code{Orbit.with_zero} derive the ratios
from the weight estimates and identify the time-zero row in
Corollary~\ref{cor:width}.

For Example~3.2, \code{Density.window} gives the count on $[R,8R]$
and \code{Density.limits} proves the two limiting ratios $2/3$ and
$1/3$. In \S\ref{sec:sparse}, \code{Separated.comparison} proves
that the same sampling set works for the rates $1/R_j$ and fails
for $1/R_j^{3/2}$. For the even samples in \S\ref{sec:assembly},
\code{Phases.comparison} treats every $0<r<1$ outside the stated
dyadic tail. The two modes $r,-r$ coincide after squaring. Replacing
$-r$ by $ir$ gives distinct squared modes. Successive differences
remove the two extra modes and give the frame bounds directly.

\subsection{Source recovery}\label{ap:profiles}
Theorems \code{joint_return}, \code{extract_profile} and
\code{profile_radius} verify the recurrence and tail arguments for
both time groups. Total boundedness is expressed by finite colorings of
the translates. Theorems \code{linear_recovery} and \code{robust_recovery}
prove Theorem~\ref{th:bounded}, including extension from a possibly
nonclosed range. Theorem \code{minimax_iff} proves both implications of
Corollary~\ref{cor:coords}. Theorem \code{lifted_recovery} verifies both directions of the block
criterion, constructing the limiting state and decoder for every
convergent input. For a strictly contractive block operator,
\code{ComplexRecovery.block_criterion} gives the complex-linear
equivalence in Theorem~\ref{th:lift} with the same bound $K$ on
the decoder norm and arbitrary initial state. For continuous time,
\code{Strong.continuous_iff} starts with strong continuity on
$[0,b]$, $\norm{T(b)}<1$ and bounded input and output operators.
\code{Strong.extend} proves uniform boundedness.
\code{Volterra.integral_formula} identifies the causal integral,
and \code{Lifting.lift_iff} constructs the three block operators and
proves both directions for $L^2$ data, with the output formula holding
almost everywhere. The theorem uses the mild equation at block
boundaries. It makes no differentiability assumption on a trajectory.
Theorem \code{continuous_minimax} starts
with the two measured half integrals, with opposite initial terms.
It proves the optimal radius over all rules, including the matching
triangular witnesses. Theorem \code{PeriodicSource.periodic_minimax}
proves the same equivalence for a single record on the whole line
and a globally $K$-Lipschitz, $4h$-periodic source. It includes the
unknown initial value. Theorems \code{PeriodicSource.anti} and
\code{PeriodicSource.band} verify the sign reversal and the
global bound on the primitive. The reflection of the left half
of the measured record supplies the second input of the finite
window result. For a single record on $[-h,h]$,
\code{SingleRecord.minimax} and \code{SingleRecord.radius} give
the sharp radius $Kh$ at noise level $Kh^2/2$. The endpoint
readings give the upper bound and the periodic examples give the
matching lower bound.

For the frequency proof, \code{frequency_block_iff} checks the common
lower bound after transformation, \code{decaying_input} handles
contraction errors and \code{finite_filter} checks telescoping.
Theorems \code{transient_ambiguity} and \code{no_decoder} handle
nonidentifiability. For Theorem~\ref{th:filter},
\code{row_tails} proves the disjoint-block estimate, and
\code{row_extension} transfers exact recovery to bounded records
matching each finite restriction. Theorems \code{Filters.row_iff}
and \code{Filters.complete_filter} treat arbitrary decaying test
columns on a measurement subspace containing the finite sequences.
They prove the row equivalence and construct the bounded decoder at
all shifts.

Theorem \code{Filters.one_sided_iff} proves the full equivalence
in Theorem~\ref{th:filter} at each fixed $K$. The definition
\code{Filters.Exact} quantifies over the input and every trajectory
satisfying the recursion. It includes membership of the measured
record in $M_N(Y)$. The proof uses \code{Filters.stable_powers}
for Gelfand's formula and \code{Filters.state_profile} for the
convergent residue sequences. The theorem \code{Filters.extract_filter}
tests zero input and delayed impulses. In the other direction
\code{Filters.column_bound} and \code{Filters.stable_filter} supply
the uniform estimate and recovery from each restart. Finally
\code{Filters.build_filter} constructs the decoder with the stated
norm bound, and \code{Filters.row_profile} computes its residue limits.
Lean expresses (4) by finite sets and pointwise sums on vectors.
Padding with zeros and absolute convergence give the prefix and
operator-norm versions displayed in the text.
In \code{Consequences.lean}, \code{Filters.universal_iff} gives the
equivalence with a single decoder for every bounded input, the
noise estimate and preservation of all periods. Theorem
\code{Filters.period_independent} checks equality of the
admissible norm bounds for any two positive periods.
Under the tap and endpoint identities of Corollary~\ref{cor:finite},
\code{ComplexRecovery.shifted_filter} verifies the telescoping
formula at every starting time. For full-state observations and
$B=I$, \code{ComplexRecovery.full_state} recovers $x_{n+1}-Ax_n$.

For the periodic problem, \code{Harmonics.parseval} proves vector-valued
Parseval on $\mathbb Z/N\mathbb Z$ with the unnormalized transform.
\code{Harmonics.multiplier} derives the frequency equation from
the recursion and $r(A)<1$. The factor $N$ cancels in the energy
comparison. \code{Cycles.inverses} and \code{Cycles.estimate} give
the inverse on all records of one period. \code{Residues.response}
proves convergence to the cyclic steady state for arbitrary starts.
\code{Profile.sharp} proves the equivalence for each prescribed
decoder norm bound in Theorem~\ref{th:period}. Its target uses the
Hilbert product norm and its domain uses the supremum norm.

For Remark~4.2, \code{Coordinates.fourier} checks that the constant
row $(1,1)$ lies off the resolvent line at $-1$, while the corresponding
Fourier coefficient vanishes. In Example~4.4,
\code{Coordinates.transient} verifies unit gain on the circle and
identical observations for two different initial inputs.
Theorem \code{Nominal.persistent} bounds the limiting error for a
nominal period. The examples in \code{Nominal.ambiguity} and
\code{Nominal.no_profile} show, respectively, cancellation of two
nominal profiles and failure of a limiting profile despite vanishing
differences at every fixed lag.

For Theorem~\ref{th:transfer}, \code{Smooth.neighborhood} corrects
each local left inverse, and \code{Smooth.compact} combines the local
formulas by a smooth partition of unity. \code{Transfer.kernel}
constructs an integrable inverse by Fourier inversion.
\code{Convolver.operator} constructs the bounded convolution on
continuous records. \code{Transfer.criterion} proves both directions
on the closed span of the continuous harmonic response pairs.
\code{Periodize.partition} verifies the weights at the endpoints
of a frequency period. \code{Discrete.periodic_sum} applies Poisson
summation and \code{Discrete.criterion} gives the discrete equivalence
on the corresponding closed span.

To pass from harmonic pairs to observations, \code{Recurrence.bohr}
derives the finite coloring from total boundedness of the translates.
Theorems \code{Recurrence.character} and \code{Recurrence.uniform}
treat the harmonics and their closed span. An eventual bound on the
difference of two records controls their profiles everywhere by
\code{Projection.tail_bound}. Theorems \code{Projection.project_eq}
and \code{Projection.norm_le} give a linear projection of norm at
most one. Theorems \code{Bands.continuous} and \code{Bands.discrete}
combine this projection with inversion on the frequency set.

In discrete time \code{Causal.step} and \code{Causal.limit} relate
the summable response to the recursion with an unknown starting state.
Theorems \code{IntegerEvolution.harmonic} and
\code{IntegerEvolution.identify} compute the multiplier and identify
the attainable records. Theorem \code{IntegerEvolution.criterion}
starts with $r(A)<1$ and a compact lift of the frequencies to
$[0,1]$ in cycles per sample.

For an exponentially stable strongly continuous semigroup,
\code{HalfLine.operator} constructs the full response.
Theorems \code{Split.split} and \code{Split.vanishing} handle the
initial state and the decaying input. The generator is described by
the right derivative at zero. Theorems \code{Generator.solves} and
\code{Generator.inverse} give the two inverse identities, summarized
in \code{Generator.resolvent}. Theorem \code{Generator.smooth} proves
smoothness in operator norm. The last steps are
\code{RealEvolution.identify} and \code{RealEvolution.criterion}.
Here the frequency parameter is $\omega/(2\pi)$.

Both criteria prove the equivalences of Theorem~\ref{th:transfer}.
The state space may be a complex Banach space. The input and
observation spaces are complex Hilbert spaces. The formal records
are bounded on $\Z$ or bounded continuous on $\R$. The evolution
starts at zero time, and both input and measurement errors may tend
to zero at an arbitrary rate. Only the positive tail determines the
profile. A one-sided record can be extended by its value at zero
without changing its norm. Theorem \code{Samples.same_constant}
proves the assertion about delayed observations by replacing the
past of a record by one value. Theorems \code{Samples.continuous}
and \code{Samples.discrete} give the gain criterion for these samples.
For Remark~4.9, \code{High.decay} treats the Fourier transform of the
zero-extended impulse response on a fixed input vector.
Theorems \code{High.no_uniform_gain} and \code{High.aliasing} verify
the loss of a uniform gain on unbounded frequency sets and the
equal-step aliasing example.

In \S\ref{separate}, \code{Nuisance.eliminate} proves that projection
off the closure of the nuisance range preserves exactly the admissible
lower bounds. Theorem \code{Nuisance.column_bounds} gives the same
bounds on sparse differences and on restrictions to at most $2r$
columns. For Proposition~\ref{prop:radius},
\code{Deterministic.error_interval} places the minimax error between
$\Omega(2\eps)/2$ and $\Omega(2\eps)$ for a real normed data space and
a nonempty metric target. Infinite suprema are allowed.

For Figure~\ref{fig:profile}, \code{ProfileFigure.transient} verifies
decay of the difference between the two curves. Theorems
\code{ProfileFigure.band} and \code{ProfileFigure.minimum} identify
the frequency interval and its sharp minimum gain $1/\sqrt{10}$.

\subsection{Burst detection}\label{ap:bursts}
Starting from the mild solution and integrable forcing,
\code{Pulse.split} and \code{Pulse.paired} derive the residual on
each half-open bin. Subtraction cancels the initial state and all
earlier events. Each pair of noisy readings contributes at most
$2\sigma$ to the error.
Theorem \code{sharp_radius} combines \code{burst_stability},
\code{scalar_upper} and \code{scalar_lower} to give the exact set of
possible errors for the real block model with independent residual
errors. Theorems \code{spaced_count} and \code{clean_majority} use one
representative per occupied bin. Theorem \code{spacing_collision}
constructs finite trains with equal increments and an explicit
Lipschitz background. Equality of trajectories from increments is
checked in \code{alternating_collision}. Theorem
\code{Spacing.threshold} proves both alternatives of
Theorem~\ref{th:gap}, including collision at $\gamma=2\beta$.

Under a strict clean majority, \code{Median.components} bounds the
error of the componentwise median. Theorems \code{Median.activity}
and \code{Median.midpoint} prove the detection and timing estimates.
For a Lipschitz inverse on the amplitude range,
\code{Median.amplitude} allows a fit within $\tau$ of the optimal
residual. With the following $k$ bins inactive,
\code{Background.integrate} and \code{Background.estimate} bound
the error after differencing by
$M\norm g\beta^{k+1}B+2^{k+1}\sigma$ under the local derivative
bound $B$.

Theorems \code{smooth_difference} and \code{noise_difference} check
the local difference bound and noise amplification. Theorems
\code{moment_ratio}, \code{prony_isolation} and \code{moment_uniqueness}
check the one-node division, the product estimate and exact uniqueness
for sums of simple exponentials. Theorems
\code{Jets.confluent_identification} and \code{Jets.recover_rates}
check the passage from the reduced moments to all polynomial and
rate coefficients in \S\ref{sec:jets}.

The extension starts with a complex Banach space, a semigroup and a
pair of sensors. The structure \code{Mild.Sensor} assumes the
semigroup law, joint continuity, local bounds and the weak derivative
identity at zero in \S\ref{weakdata}. Time is extended to negative
arguments by a continuous locally bounded extension, for instance
by $T(0)$. Only nonnegative lags enter the solution.
Theorems \code{Mild.integrated_orbit}, \code{Mild.jump_eq} and
\code{Mild.convolution} derive the three terms of the integrated
equation, including Bochner integrability and the Fubini step.
Theorems \code{Mild.drift} and \code{Mild.continuous_input}
supply \code{Bins.Drift} for one impulse and for integrable forcing,
respectively.

For Proposition~\ref{prop:tails}, \code{Mild.rates} compares two vector
mild solutions with unrelated initial states. The scalar models in
\code{Mild.Model} are imposed almost everywhere on the bin. Values of
a decaying forcing at isolated onsets do not affect these integrals.
The passage to the scalar record is \code{Mild.projected_train}.
The theorem \code{Tails.local_test} constructs the smooth cutoff tests from the
bin and its margin. The proof represents a function and its successive
derivatives by a sequence linked by \code{HasDerivAt}.
Theorems \code{Tails.kill_background} and \code{Tails.pair_pulse}
prove the two integration identities. The theorem
\code{Tails.polynomial_background} supplies this representation for
complex polynomials restricted to the real axis. The theorem
\code{Tails.weak_rates} derives the moment formula from the measured
state and generator term. The theorem \code{Tails.unknown_times}
chooses a common family of $2sd$ tests and proves equality of both
the unknown supports and the amplitude functions. It compares
different finite sets by extending the coefficients by zero to their
union. Both records may have different polynomial backgrounds, old
tails and measured generator terms. Each support consists of exactly
the times with nonzero amplitude vector.

For simple impulses, \code{Bins.weak_moment} starts from the integrated
scalar drift equation with integrable drift and a right-continuous
sum of jumps. Theorems \code{Bins.residual_sample} and
\code{Bins.harmonic_zero} derive the harmonic measurement and cancel
constant backgrounds. Theorem \code{Bins.from_observations} uses
injectivity on the half-open bin and recovers all the coefficients
on a common list of distinct candidate times from as many positive
harmonics as there are candidates. Different constant backgrounds
and different measured generator terms are allowed.

For noisy data, \code{Bins.one_moment_error} bounds the contribution
of a background within $\rho$ of a constant by $\rho(r-l)$.
Theorem \code{Bins.single_noisy_bin} in \code{Consequences.lean}
starts from the integrated drift, one jump and two measured moments
with additional errors at most $\sigma$. For
$\sigma+\rho(r-l)\le\eps<|a|$ it checks division, normalization,
the amplitude estimate and the circular time bound. The time
error $u$ is a signed displacement of at most half a period with
$\widehat\zeta=\zeta(\tau+u)$. For Proposition~\ref{prop:posterior},
\code{Mild.measured_estimate} runs from the vector mild solution
and noisy records to the physical time guarantee.
Theorems \code{Bins.sample_error} and \code{Bins.observed_ratio}
control the measurements and amplitude. Theorems
\code{Bins.unroll_spec} and \code{Bins.observed_time} check the
representative and the observable endpoint test. For
Corollary~\ref{cor:mesh}, \code{Quadrature.error} proves the
right-endpoint error by telescoping a monotone control $V$ with
$|W_k(y)-W_k(x)|\le V(y)-V(x)$ for $x\le y$.
\code{Quadrature.reading_bound} applies the estimate to the harmonic
integrands and \code{Quadrature.measured} takes the finite readings
through to the amplitude and physical time bounds.
Theorem \code{Quadrature.variation_control} constructs $V$ from
cumulative variation. With total variation at most $L$ for each of
the two integrands, \code{Quadrature.finite_rule} yields $\kappa=Lh$
on a mesh of maximum step $h$. The single-jump hypothesis and the
endpoint test for the physical time estimate remain in force.

\subsection{Nonlinear and phaseless data}\label{ap:phase}
Under the realization and projection hypotheses of
Proposition~\ref{prop:nonlin}, \code{ComplexRecovery.realizable_profiles}
proves the equivalence between bounded complex-linear recovery and a
bounded complex-linear left inverse.
Theorem \code{asymptotic_decoder} starts with a state recursion and
a one-sided noisy record. It constructs an observer and a rule on all
records and proves the two-sided profile estimate of
Theorem~\ref{th:observer}. The pointwise causal estimate is
\code{causal_observer}. The proof admits both nonvanishing tolerances
and vanishing input transients. For the earlier profile iteration,
\code{response_family}, \code{nonlinear_decoder} and
\code{profile_recovery} verify the abstract existence and inverse
arguments. The theorem \code{Bohr.bohr_decoder} constructs the response and
inverse on bounded sequences indexed by $\Z$. It computes the
feedback bound in Theorem~\ref{th:nonlinear}, gives convergence and
the inverse Lipschitz bound, and proves preservation of the finite
translate condition. The theorem \code{Bohr.attraction} handles the
one-sided transient. Periodicity also follows from the commutation
identity for translations.

Theorems \code{target_phase_iff}, \code{phase_stability_iff} and
\code{normalized_phase_iff} verify the sign criterion and the sharp
stability test for every squared constant. The last one normalizes
both target vectors separately. Theorem \code{phase_optimum}
proves that the joint infimum is the greatest admissible squared
constant. Theorem \code{partition_optimum}
separates the two infima of squared norms and attains the minimum over
partitions. It proves strict positivity exactly for target recovery
up to sign. The key bound, \code{part_strict}, constructs a factor
through the finite-dimensional measurement range even when the input
space has infinite dimension. The theorem \code{intensity_iff} checks the
complex lifted target criterion in coordinates. For the matrix
formulation in \S\ref{intensities}, \code{LiftedData.criterion}
recovers the projected factors up to a common unit scalar, including
the zero case. With a lower bound $c$ on lifted differences,
\code{LiftedData.stability} gives a Frobenius error at most
$2\eps/c$ between two fits of accuracy $\eps$. This estimate
concerns the lifted target $PXP^*$.

\subsection{System identification}\label{ap:generator}
The real criterion is checked for all times by
\code{identification_iff} and for dense times by \code{dense_time_iff}. Their complex versions are in \code{ComplexFlow}.
In that namespace \code{total_dense} replaces the dual annihilator
condition by actual density of spans. The theorem \code{graph_dense}
proves the right derivative test of \S\ref{sec:generator} on dense
times. The theorem \code{calibrated_iff} proves both directions of the
criterion for joint recovery of the semigroup and the full generator
graph in Theorem~\ref{th:identify}. It uses reflection and projection.

For the perturbation argument, \code{Duhamel.reach} and
\code{Duhamel.observe} construct a distinct semigroup with the same
data when reachability or observability fails. If the reachable
space is nonzero and proper, choose a rank-one $K$ vanishing there
with range in that space. In the unobservable case with $C\ne0$,
take the range in $N$ and a functional factoring through $C$. Then
$KT(t)K=0$. The perturbation series stops after its first correction.
Theorems \code{Duhamel.both} and \code{Duhamel.graph} verify the
two integral formulas and the change of generator. Zero probes or
a zero sensor permit the simpler rescaling $e^tT(t)$, treated in
\code{Duhamel.scale_both}. Theorems \code{Duhamel.factorial}
and \code{Duhamel.converges} give the factorial bound and convergence
of the series for a general bounded perturbation.

The theorem \code{ComplexFlow.single_unknown} covers
Corollary~\ref{cor:single} with an uncalibrated initial state. It checks
both implications for joint identification of the state, semigroup
and generator graph. In Example~7.3, \code{Coordinates.interchange}
checks both rank conditions at times zero and one, as well as
equality of the two observed trajectories for all times.

\subsection{Visible spectra}\label{ap:visible}
Theorems \code{visible_dvd_iff}, \code{sensor_dvd_iff},
\code{altered_chain} and \code{visible_size} construct the monic
generators, prove divisibility and give the dimension bound. Theorems
\code{strip_primary} and \code{primary_level} give the multiplicity test
of Proposition~\ref{prop:strip}. Theorems \code{altered_samples} and
\code{identified_polynomial} verify the $2r$ test including systems of
unequal dimensions. For Proposition~\ref{prop:rec},
\code{Prefix.reconstruct} works directly with vector sequences.
Given an order bound $r$, the first $2r$ exact samples determine
the unique monic recurrence of least order. The zero sequence has
order zero. The theorem \code{perturbed_fit} checks the
coefficient error estimate.

Theorems \code{finite_grid_zero} and \code{mixed_clocks} verify the
uniqueness proof of Theorem~\ref{th:clocks} starting with the two
matrix exponentials and ending with equality of the visible polynomials.
This proof includes irrational-time density, the finite-dimensional
inverse step and differentiation. Theorem \code{jordan_orders} constructs the commuting
idempotent onto the primary kernel and proves the multiplicity
formulas (9), including the test of all later powers for a single
probe. Theorem \code{generic_probe} proves the exceptional set
description and existence of a probe outside it. Theorems
\code{Hankel.entries}, \code{Hankel.column_span} and \code{Hankel.shifts}
check the entries, invariance and uniqueness of the induced shifts
on the column space, including their group law. In any finite-dimensional
complex Banach algebra, \code{Clocks.generated_algebra} proves
$\C[U,V]=\C[G]$. The proof includes inversion inside a finite-dimensional
subalgebra and differentiation of the full group.
Theorem \code{Clocks.two_exponentials} proves uniqueness from a pair
of exponentials, including scalar unwrapping. For Proposition~\ref{prop:joint}, the extension
proves \code{Clocks.fixed_column} and \code{Clocks.joint_vanish} by
density and induction. Theorems \code{Clocks.pow_deriv} and
\code{Clocks.log_deriv} differentiate the two finite expressions.
Theorem \code{Clocks.finite_log_on} evaluates the logarithm on each
column, and \code{Clocks.column_order} proves the order comparison.
Theorem \code{Clocks.primary_recovery} starts with the two sampled
exponentials of a generator, an irrational clock ratio and an arbitrary
candidate $\lambda$. It proves both directions of the joint kernel
test at every positive order and the formula for the action of the
generator. The statement uses right factors in a complex Banach algebra.
For square matrices each column can be tested by a matrix with just
that column nonzero.

The retained eigenvalue pairs are characterized in
\code{Pairs.pairs_iff}. For each exact system, \code{Pairs.search}
gives a single finite radius that works for all retained pairs.
By \code{Pairs.reconstruction}, assembling the primary spaces
then gives the graph of the generator at this radius and at every
larger one.

Finally \code{Realization.from_rectangle} starts with a dimension
bound $r>0$, a record agreeing with the model for $0\le n,m<2r$,
a nonzero first clock and an irrational clock ratio. The statement
permits any values outside that rectangle. The three arrays are built
from sample entries by \code{Realization.stack}. Theorem
\code{Realization.hankel_generator} gives the generator on the range
of the first array. The endpoint proves the reconstruction relation
for any two maps fitting the shifted arrays, equality of every
real-time output and equality of the monic visible polynomials.
Theorems \code{Realization.unique} and \code{Realization.same_record}
give the intermediate uniqueness and readout identities.
This is an exact mathematical relation. The proof gives no uniform
search radius, finite-precision equality test or guarantee for noisy
Hankel data.

For the example in Figure~\ref{fig:clocks}, \code{Grid.visible}
shows that the output at $j+k\sqrt2$ vanishes precisely on the two
axes, for all nonnegative integers $j,k$. Theorems \code{Grid.axes}
and \code{Grid.interior} give the corresponding statements for an
arbitrary irrational ratio. In Example~\ref{ex:blind},
\code{Pictures.simple_modes} and \code{Pictures.mixed} give the four
distinct frequencies and the sine-product formula for the magnitude.
For Remark~8.7, \code{High.unstable} constructs arbitrarily large
frequencies whose records on a fixed finite mixed grid are arbitrarily
close to the constant record and agree with it on the first clock.

For Example~8.8, \code{JordanExample.fold} gives the collision at
integer times. Theorem \code{JordanExample.rank_three} proves that
the $9\times9$ mixed Hankel matrix has rank three. In model coordinates,
\code{JordanExample.kernels} describes the free coordinates of the
joint kernels. At orders one through three their dimensions are
$(1,2,2)$ and $(1,1,1)$ for the two visible exponents, and $(0,0,0)$
for the rejected alias. Theorem \code{JordanExample.finite_log}
computes the generator in these coordinates.

\subsection*{Numerical illustrations}
Figures~\ref{fig:rod}, \ref{fig:profile} and \ref{fig:clocks}
were generated in Wolfram Cloud. The supplementary material includes
the notebook and the vector graphics. All 23 numerical tests in
\code{numerical/examples.py} passed. The 23 theorems in
\code{Snapshots.lean} check comparisons on the recorded scalar
outputs, one theorem per test.
The file \code{Recorded.lean} also treats the real and imaginary
parts of the eight moments and of the two generator matrices.
Each saved binary value enters these proofs as an exact rational
number. The comparisons certify inequalities for this run. They
give no general error bound for the quadrature, root finding,
eigenvalue computations or singular value decomposition.

For the first seven blocks of Example~3.2 with $s_j=4^{-j}$,
$0\le j\le6$, the extreme squared singular values are $1.02054$
and $0.00411$ to five decimals. Other checks count the intersections
in \S\ref{sec:sparse} and verify the window overlaps in
\S\ref{sec:assembly}. For the $35$ by $35$ matrix $(0.12^{|i-j|})$,
width eight gives a lower estimate of $0.75659$ and the computed
least eigenvalue is $0.78629$. The periodic test of
Theorem~\ref{th:cts} covers five periods.

For Proposition~\ref{prop:tails}, eight integrated moments agree with
the predictions to within $10^{-6}$. The fitted onsets are $0.175$
and $0.610$. In Proposition~\ref{prop:posterior}, the estimate
$0.815196$ for a true onset of $0.815$ has radius $0.00836$.
The amplitude error is $0.00455$ against an upper bound of $0.05082$.
The script compares two quadrature orders. For
Theorem~\ref{th:observer}, the observed coordinate exceeds
$2.5\cdot10^7$ at step 24 while the last input error is below
$1.2\cdot10^{-7}$. In Example~8.8, \code{Recorded.frobenius}
proves that the Frobenius distance between the two recorded
$3\times3$ generator matrices in singular-vector coordinates is
less than $10^{-10}$.

\subsection*{Reproducing the checks}
The file \code{audit.json} records the source location and axiom
dependencies of each declaration. The file \code{lean-toolchain}
specifies the compiler, and \code{lake-manifest.json} pins the
dependencies. From the root of the extracted archive, run
\begin{quote}\small
\code{lake exe cache get}\\
\code{lake build}\\
\code{lake env lean --run checks/Replay.lean}\\
\code{lake env lean --run checks/Dependencies.lean}
\end{quote}
The first check replays the project over its external imports.
The second checks the dependency groups. To print the individual
reports, run \code{lake env lean checks/AllResults.lean}.
The archived reports are in \code{verification.txt}.
The command \code{python audit.py --recorded} compares the sources
and the archived reports without invoking Lean.
For the numerical checks, use Python with NumPy installed.
\begin{quote}\small
\code{python numerical/verify_inputs.py}\\
\code{python numerical/examples.py}
\end{quote}
The first command regenerates the two numerical proof files in
memory and compares them with the archived sources. The second
reruns the experiments. Rounding in a new run may depend on the
numerical libraries.

\section*{Acknowledgments}
The author is particularly grateful to Akram Aldroubi for entrusting
him with the August 2026 draft of his book \cite{Book} and for the
open problems that gave rise to this article. It is a pleasure to
acknowledge the influence of his work, his exposition and his
generosity in sharing mathematics still in the making. The question
concerning normal reductive operators was posed jointly by Akram
Aldroubi, Longxiu Huang and Armenak Petrosyan \cite{AHP}.

\subsection*{Use of generative AI}
OpenAI Codex assisted with literature searches, mathematical arguments,
counterexamples, drafting, Lean proofs and numerical tests.
Appendix~\ref{formal} records the scope of the formal checks.

\end{document}